\documentclass
[
    a4paper,
    DIV=14,
    abstract=true,
    numbers=noenddot
]
{scrartcl}

\usepackage[pdffitwindow=false,
            plainpages=false,
            pdfpagelabels=true,
            pdfpagemode=UseOutlines,
            pdfpagelayout=SinglePage,
            bookmarks=false,
            colorlinks=true,
            hyperfootnotes=false,
            linkcolor=blue,
            urlcolor=blue!30!black,
            citecolor=green!50!black]{hyperref}
            
\usepackage[english]{babel}
\usepackage[mathscr]{euscript}
\usepackage{lmodern}
\usepackage{array}
\newcolumntype{P}[1]{>{\raggedright\arraybackslash}p{#1}}

\usepackage
{
    amsmath,
    amssymb,
    amsthm,
    array,
    authblk,
    bbm,
    bm,
    cleveref,
    colortbl,
    dsfont, 
    graphicx,
    mathtools,
    nicefrac,
    nicematrix,
    pifont,
    physics,
    tabularx,
    tikz,
    todonotes,
    subcaption,
    stmaryrd,
    algorithm,
    algpseudocode,
}
\usepackage{listings}
\usepackage{multirow}%
\usepackage{amsfonts}%
\usepackage{amsthm}%
\usepackage{mathrsfs}%
\usepackage[title]{appendix}%
\usepackage{xcolor}%
\usepackage{textcomp}%
\usepackage{manyfoot}%
\usepackage{booktabs}%
\usepackage{algorithmicx}%
\usepackage{listings}%
\usepackage{stmaryrd}
\SetSymbolFont{stmry}{bold}{U}{stmry}{m}{n}

\usepackage[shortlabels]{enumitem}
\newcommand{\ts}{\hspace*{0.1em}}

\newcommand{\Hh}{\mathbb{H}}

\newcommand\xqed[1]{\leavevmode\unskip\penalty9999 \hbox{}\nobreak\hfill \quad\hbox{#1}}
\newcommand{\exampleSymbol}{\xqed{$\triangle$}}

\theoremstyle{thmstyleone}%

\newtheorem{theorem}{Theorem}[section]
\newtheorem{definition}[theorem]{Definition}
\newtheorem{lemma}[theorem]{Lemma}
\newtheorem{remark}[theorem]{Remark}

\newtheorem{example}[theorem]{Example}

\DeclareMathOperator*{\argmin}{arg\,min}

\DeclareMathOperator{\mspan}{span}

\allowdisplaybreaks

\title{Data-driven approximation of the Koopman superoperator for infinite-dimensional systems}

\author[1,*]{Eirini Ioannou}
\author[1,2]{Torben Sell}
\author[1,3]{Stefan Klus}
\affil[1]{Maxwell Institute for Mathematical Sciences, University of Edinburgh and Heriot--Watt University, Edinburgh, UK}
\affil[2]{School of Mathematics, University of Edinburgh, Edinburgh, UK}
\affil[3]{School of Mathematical \& Computer Sciences, Heriot--Watt University, Edinburgh, UK}
\affil[*]{Corresponding author: E.Ioannou-1@sms.ed.ac.uk}
\date{}

\begin{document}
\maketitle

\begin{abstract}
Transfer operators such as the Koopman operator and the Perron--Frobenius operator provide a global view of the behavior of complex dynamical systems. These linear infinite-dimensional operators describe the evolution of observables or probability densities and capture the full nonlinear dynamics of the underlying system. While transfer operators associated with ordinary differential equations and stochastic differential equations are in general well understood, transfer operators for infinite-dimensional systems such as partial differential equations have received little attention so far. We define the Koopman superoperator for infinite-dimensional systems, which propagates operators rather than observables forward in time. We show that the Koopman superoperator, projected onto a finite-dimensional subspace of operators, can be estimated from functional data using a novel algorithm called functional extended dynamic mode decomposition (functional EDMD). This allows us to compute eigenoperators, which can be interpreted as coordinate transformation that linearize the dynamics, but also to perform system identification and to predict the evolution of the system. The results are illustrated with the aid of guiding examples and benchmark problems including the heat equation, the Fokker--Planck equation corresponding to a mean-field model, and the two-dimensional Kuramoto--Sivashinsky equation.
\end{abstract}

\section{Introduction}

Many time-evolving real-world processes such as fluid flows~\cite{applications_physics}, molecular dynamics~\cite{molecular_dynamics}, biological systems~\cite{applications_biology}, and financial markets~\cite{applications_finance} can be described by dynamical systems. Understanding the behavior of such systems facilitates their analysis and prediction, thereby contributing to advances in science and engineering and establishing dynamical systems theory as an important area of mathematical research. Transfer operators provide insights into characteristic global properties of complex dynamical systems, including invariant distributions, metastable sets, transition rates, and implied timescales~\cite{ko31, chaos, Dellnitz1999, Mezic05, Koopmanism, KKS16}, and allow us to represent nonlinear dynamical systems by linear but infinite-dimensional operators. Research so far has mostly focused on the data-driven estimation of transfer operators associated with finite-dimensional systems \cite{edmd, WRK15, MPWN18, Klus_2020, koopman_lit}.

Transfer operators for infinite-dimensional systems, such as partial differential equations and integro-differential equations, have received little attention, with notable exceptions being the following: In~\cite{ge4}, an analogue of the Koopman operator was defined on a separable $L_2$ space of functionals, whereas~\cite{ge5} defines the composition operator on the space of bounded continuous functionals and investigates the properties of the associated Lie generator. The approach described in~\cite{ge6} leverages the framework of strongly continuous semigroups by considering a space of bounded continuous functionals equipped with a mixed topology. In~\cite{ge6, ge7}, the Koopman operator framework has been considered for studying the spectral properties of nonlinear partial differential equations. In \cite{generalised_edmd}, an approach that can be regarded as a generalization of EDMD \cite{edmd} to infinite-dimensional systems, was introduced. The proposed method estimates a finite-dimensional approximation of the Lie generator associated with the Koopman semigroup and can also be used for system identification. The same algorithm is used in the paper \cite{distributional_koopman} for the analysis of random dynamical systems, where only aggregate distributional data is available. Similarly, \cite{wass} approximates the propagator using distributional snapshots by leveraging the Wasserstein metric and functional optimization. In \cite{fdmd}, dynamic mode decomposition is extended to infinite-dimensional systems. Additionally, various embedding techniques for the estimation of finite-dimensional invariant sets of infinite-dimensional systems have been developed in \cite{DHZ16, ZDG18, PHNPSW25}.

In this paper, we develop a transfer operator framework for infinite-dimensional dynamical systems. We define the Koopman superoperator, which propagates operators rather than observables forward in time, and show how finite-dimensional approximations of the operator, projected onto a space spanned by basis operators, can be estimated from functional data. The Koopman superoperator differs from the definition of the conventional Koopman operator in that it acts on operators rather than observables \cite{Koopmanism} or functionals \cite{generalised_edmd}. Our approach allows us to compute spectral properties of the Koopman superoperator, which reveal insights into the underlying dynamics. The new algorithm presented in this paper, which estimates the projected Koopman superoperator using functional data, is called functional extended dynamic mode decomposition (functional EDMD). 

In contrast to previously proposed algorithms, the approximation of the object describing the underlying system in our work is not based on basis functions, basis functionals, or embeddings, but rather on basis operators. We estimate an operator that acts on operators: the Koopman superoperator, and its eigenoperators. We make use of the eigenoperators for identifying transformations that linearize the underlying system and for forecasting dynamics. Additionally, we perform system identification using the approximated generator. We will show that our algorithm outperforms generalized EDMD \cite{generalised_edmd} and PDE-FIND \cite{pdefind} in terms of accuracy. Our main contributions are as follows:
\begin{enumerate}[leftmargin=4ex, itemsep=0ex, topsep=0.5ex, label=\roman*)]
    \item We define the Koopman superoperator and its infinitesimal generator and analyze their properties.
    \item We develop an algorithm for estimating the projected Koopman superoperator using functional data and prove convergence of the estimated Koopman superoperator in the infinite data limit.
    \item We describe how the Koopman superoperator can be used for system identification and prove that the estimated coefficients of the basis operators (provided that the dictionary contains all the required terms) converge to the exact coefficients as the lag time goes to zero.
    \item Furthermore, we present numerical results for a set of benchmark problems that illustrate the accuracy and versatility of our methodology for estimating eigenoperators, performing system identification, and forecasting.
\end{enumerate}

Infinite-dimensional dynamical systems and the Koopman superoperator will be introduced in Section~\ref{sec:Background}. The novel functional data-based algorithm for learning the superoperator from data, including different applications, will be described in Section~\ref{sec:estimating_the_generalized_propagator}. Additionally, we will analyze the convergence of the estimated superoperator. A comparison of our algorithm with related approaches will be presented in Section \ref{sec:alternative}. The efficiency and accuracy of the proposed algorithm will be demonstrated via numerical examples in Section \ref{sec:numerical results}. Limitations and future work will be discussed in Section \ref{sec:conclusion}.

\section{Infinite-dimensional dynamical systems}
\label{sec:Background}

We start by describing the general framework we are working with and then  define the Koopman superoperator, which provides insights into the global dynamics of infinite-dimensional dynamical systems and is the main focus of this paper.

\subsection{Problem setting}

We first outline the general problem setting, closely following the exposition in~\cite{generalised_edmd}. Let $\Hh$ be a separable Hilbert space with inner product $\langle \cdot, \cdot \rangle_{\Hh}$ and induced norm $\|\cdot \|_{\Hh} = \langle \cdot, \cdot \rangle^\frac{1}{2} $, and let $\mathcal{Z} \colon \Hh \rightarrow \Hh$ be a potentially nonlinear operator. We consider infinite-dimensional dynamical systems of the form
\begin{equation} \label{eqn:pde}
    \frac{ \partial u(x,t)}{\partial t}= \mathcal{Z}(u(x,t)),
\end{equation}
with initial condition $u(x,0) = u_0(x)$, and $x \in \mathbb{X} \subseteq \mathbb{R}^d$. The operator $\mathcal{Z}$ could be, for instance, a differential operator or integral operator. While generally $u \colon \mathbb{X} \times \mathbb{R}^+ \rightarrow \mathbb{R}$, for fixed $t \in \mathbb{R}^+$, we have $u(\cdot,t) \in \Hh$. We assume that $\mathcal{Z}$ generates a semiflow $(\phi^t)_{t \geq 0} \colon \mathbb{H} \rightarrow \mathbb{H}$ such that $\phi^t(u_0) = u(\ts\cdot\ts,t)$. More precisely, $u(\ts\cdot\ts,t)$ is the classical solution of~\eqref{eqn:pde} with initial condition $u(\ts\cdot\ts,0) = u_0(\ts\cdot\ts)$. We also assume that each map $\phi^t \colon \mathbb{H} \rightarrow \mathbb{H}$, with $t \geq 0$, is continuous and that the mapping $t \mapsto \phi^t(u)$ is continuous from $\mathbb{R}^+$ into $\mathbb{H}$.

\begin{definition}[\cite{functional_analysis}]
    An arbitrary operator $\mathcal{W} \colon \mathbb{D} \subset \Hh \rightarrow \Hh$ is continuous at $u_0 \in \mathbb{D}$ if any sequence $\big\{u_n\big\}_{n=1}^{\infty} \subset \mathbb{D}$ with $\| u_n - u_0\|_{\Hh} \rightarrow 0$ implies $\| \mathcal{W}(u_n) - \mathcal{W}(u_0)  \|_{\Hh} \rightarrow 0$ as $n \rightarrow \infty$. The operator $\mathcal{W}$ is said to be continuous if it is continuous everywhere in its domain.
\end{definition}

Let $\mathbb{W}$ be the space of continuous operators $ \mathcal{W} \colon \mathbb{D} \rightarrow \Hh $, where the domain $\mathbb{D} \subset \Hh$ is such that for any $u \in \mathbb{D}$, it holds that $\phi^t(u) \in \mathbb{D}$. The Koopman superoperator, which we will define below, acts on operators. In order to be able to estimate this operator, we will project it onto a subspace spanned by $n$ basis operators $\big\{\mathcal{W}_i\big\}_{i=1}^n$, spanning an at most $n$-dimensional subspace of $\mathbb{W}$, which we denote by $\mathbb{W}_n$. An illustrative example of operators in $\mathbb{W}$ can be found in Example \ref{ex:u_usq}.

\subsection{The Koopman superoperator}
\label{subsec:distPF}

In this subsection we discuss the propagator and the Koopman superoperator, which both describe the evolution of the underlying dynamical system. We show that the Koopman superoperator is linear on an infinite-dimensional space, the space $\mathbb{W}$ of operators. The propagator describes the evolution of functions forward in time in accordance with the dynamics of the underlying system.

\begin{definition}[Propagator] \label{def:pf}
The semigroup of propagators $(\phi^t)_{t \geq 0}$ associated with \eqref{eqn:pde} is defined by $\phi^t(u_0) = u(\cdot,t)$.
\end{definition}

In what follows, we will refer to the semiflow $\phi^t$ as the propagator associated with the infinite-dimensional system \eqref{eqn:pde}.

\begin{example} \label{ex:u_usq}
Consider the system
\begin{equation*}
    \frac{\partial u}{\partial t} = u + u^2,
\end{equation*}
with $\mathbb{X} = \mathbb{R}$ and $t \in [0,T]$ for $T > 0$. Let $\Hh$ be the space of smooth (i.e., infinitely many times differentiable) functions and assume $u(x,0)=u_0(x) \in \mathbb{D}$, where $\mathbb{D} = \mathbb{H}$. The solution at time $t$ is
\begin{equation*}
   \phi^t(u(x,0)) = u(x,t) = \frac{u(x,0)e^t}{1-u(x,0)(e^t-1)}.
\end{equation*}
Some examples of elements of $\mathbb{W}$ are
\begin{equation*}
    \mathcal{W}(u) = u, \quad \mathcal{W}(u) = u^2, \quad \mathcal{W}(u) = \frac{\partial^2 u}{\partial x^2}.\tag*{\exampleSymbol}
\end{equation*}
\end{example}

The previously mentioned propagator is in general not linear with respect to its input $u \in \Hh$, unless \eqref{eqn:pde} is linear. This motivates the definition of an operator that describes such systems and is linear. We thus now define the Koopman superoperator that propagates operators rather than functions or functionals. The naming convention is based on similar concepts found in quantum mechanics, see, e.g., \cite{superoperator}.

\begin{definition}[Koopman superoperator] \label{def:genpf} The semigroup of Koopman superoperators $\boldsymbol{\mathscr{K}}^{t} \colon \mathbb{W} \rightarrow \mathbb{W}$, for $t \geq 0$, associated with \eqref{eqn:pde} is defined to be
\begin{equation*}
    \boldsymbol{\mathscr{K}}^{t}  \circ \mathcal{W} = \mathcal{W} \circ \phi^{t}.
\end{equation*}
That is, $\boldsymbol{\mathscr{K}}^{t}  \mathcal{W}(u) = \mathcal{W} (\phi^{t}(u))$ for all $\mathcal{W} \in \mathbb{W}$ and all $u \in \mathbb{D}$.
\end{definition}

The Koopman superoperator is linear since for all $\alpha, \beta \in \mathbb{R}$ and $\mathcal{W}_1, \mathcal{W}_2 \in \mathbb{W}$, it holds that
\begin{align*}
    \boldsymbol{\mathscr{K}}^{t}  \circ (\alpha \mathcal{W}_1 + \beta \mathcal{W}_2) &= (\alpha \mathcal{W}_1+ \beta \mathcal{W}_2) \circ \phi^{t}\\ &= \alpha \mathcal{W}_1 \circ \phi^{t} + \beta \mathcal{W}_2 \circ \phi^{t}\\ &= \alpha \ts \boldsymbol{\mathscr{K}}^{t}  \circ  \mathcal{W}_1 + \beta \ts \boldsymbol{\mathscr{K}}^{t}  \circ  \mathcal{W}_2.
\end{align*}

\begin{remark}
Note that the Koopman superoperator is linear with respect to operators $\mathcal{W} \in \mathbb{W}$, but not with respect to the input of $\mathcal{W}$, i.e., $u \in \mathbb{D}$.
\end{remark}

\begin{example}
Consider the system defined in Example \ref{ex:u_usq}. If $\mathcal{W}(u)=u^2$, then the Koopman superoperator $\boldsymbol{\mathscr{K}}^{t} $ acts in the following way:
\begin{align*}
    \boldsymbol{\mathscr{K}}^{t}  \mathcal{W} (u(x,0)) &= \mathcal{W} (u(x,t)) = u(x,t)^2 \\&=  \frac{u(x,0)^2e^{2t}}{(1-u(x,0)(e^t-1))^2}.
\end{align*}
That is, $\boldsymbol{\mathscr{K}}^{t} $ maps the operator $\mathcal{W}$ to the operator $\widetilde{\mathcal{W}}$ defined by  $\widetilde{\mathcal{W}} (u)=\frac{u^2 e^{2t}}{(1-u \ts (e^t-1))^2}$. \exampleSymbol
\end{example}

The Koopman superoperator acts like the propagator introduced in Definition \ref{def:pf} only if $\mathcal{W}$ is the identity operator $\mathcal{W}(u) = u$.

\begin{definition}[Generator of the Koopman superoperator] \label{def:pf_generator}
The Lie generator of the semigroup $(\boldsymbol{\mathscr{K}}^{t} )_{t \geq 0}$ is the linear operator $\boldsymbol{\mathscr{L}} \colon \mathbb{W} \rightarrow \mathbb{W}$ that satisfies
\begin{equation*}
    \boldsymbol{\mathscr{L}} \circ \mathcal{W} (u) = \lim_{t \rightarrow 0} \frac{\boldsymbol{\mathscr{K}}^{t}  \mathcal{W} (u)- \mathcal{W} (u)}{t}
\end{equation*}
for all $ u \in \mathbb{D} $ and all $ \mathcal{W} \in \mathbb{W} $.
\end{definition}

\subsection{Eigenoperators of the Koopman superoperator}
\label{subsec:eigenoperators_theory}

Similar to eigenfunctions of the Koopman operator, we define the eigenoperators of the Koopman superoperator. An eigenoperator of the Koopman superoperator, for some fixed $t>0$, is defined to be an operator $\mathcal{E} \colon \mathbb{D} \rightarrow \mathbb{H}^{\mathbb{C}}$, where $\mathbb{H}^{\mathbb{C}}$ is the complexification of $\mathbb{H}$ (as defined in \cite[Problem 1.7]{conway}), for which it holds that
\[ \boldsymbol{\mathscr{K}^{t}} \mathcal{E}(u) = \lambda \ts \mathcal{E}(u)\]
for all $u \in \mathbb{D}$, with $\lambda \in \mathbb{C}$. We remark that products of eigenoperators are also eigenoperators since
\begin{align*}
    \boldsymbol{\mathscr{K}}^{t} (\mathcal{E}_k \mathcal{E}_l)(u)
        &= \mathcal{E}_k(\phi^t(u)) \ts \mathcal{E}_l(\phi^t(u))
        = \lambda_k \ts \mathcal{E}_k(u) \lambda_l \ts \mathcal{E}_l(u)
        = \lambda_k \lambda_l (\mathcal{E}_k \mathcal{E}_l)(u).
\end{align*}

\begin{remark}
Note that $ \mathcal{E}(u)$ does not necessarily correspond to an eigenfunction of the standard propagator $\phi^t$. For an eigenoperator $\mathcal{E}$ of $\boldsymbol{\mathscr{K}}^{t} $, we have $\boldsymbol{\mathscr{K}}^{t} \mathcal{E}(u) = \mathcal{E}(\phi^t(u)) = \lambda \ts \mathcal{E}(u)$. This does not necessarily imply that $\phi^t(u) = \lambda u $. However, if $ \mathcal{E}$ and $\phi^t$ commute then $ \mathcal{E}(u)$ would be an eigenfunction of $\phi^t$ for all $u \in \mathbb{D}$.
\end{remark}

\subsubsection{Construction of eigenoperators for linear systems}

Assume now that the operator $\mathcal{Z}$ in \eqref{eqn:pde} is linear. If we know the eigenfunctions of the adjoint of $\phi^t$, then we can construct eigenoperators of $\boldsymbol{\mathscr{K}}^{t}$ as described in the following lemma.

\begin{lemma}
\label{lem:eigenoperators_linear}
Let $(\phi^t)^*$ be the adjoint of $\phi^t$. Assume $\varphi_l$ is an eigenfunction of $(\phi^t)^*$, i.e., $(\phi^t)^* \varphi_l = \lambda_l \ts \varphi_l$, then $\mathcal{E}_l(u) := \langle \varphi_l, u \rangle_{\Hh} \ts \xi$ is an eigenoperator of $\boldsymbol{\mathscr{K}}^{t}$ for any $\xi \in \Hh$.
\end{lemma}

\begin{proof}
We have
\begin{align*}
    \boldsymbol{\mathscr{K}}^{t} \mathcal{E}_l (u)
        &= \langle \varphi_l, \phi^t(u) \rangle_{\Hh} \ts \xi
        = \langle (\phi^t)^* \varphi_l, u \rangle_{\Hh} \ts \xi
        = \langle \lambda_l \varphi_l, u \rangle_{\Hh} \ts \xi
        = \lambda_l \ts \mathcal{E}_l (u). 
\end{align*}
\end{proof}

Using this construction, we can generate infinitely many eigenoperators with the same eigenvalue.

\begin{remark}
Note that this is closely related to the construction of eigenfunctionals of Koopman operators associated with infinite-dimensional systems. Eigenfunctionals $\zeta_l$ are in this case given by $ \zeta_l(u) = \langle \varphi_l, u \rangle_{\Hh} $ as shown in \cite{generalised_edmd}.
\end{remark}

\subsubsection{Examples}

In order to illustrate the notion of eigenoperators, we consider two guiding examples.

\begin{example}[Eigenoperators of the Ornstein--Uhlenbeck equation] \label{ex:OU}
The Fokker--Planck equation associated with the Ornstein--Uhlenbeck process is given by
\begin{equation*}
    \frac{\partial u}{ \partial t} = \kappa \frac{\partial  (xu)}{\partial x} + \frac{1}{\beta}\frac{\partial^2 u}{\partial x^2}
\end{equation*}
where $\kappa \in \mathbb{R}$ and $\beta>0$. The invariant density $\rho_{\infty}$, satisfying $\frac{\partial \rho_{\infty}}{\partial t}=0$, is
\begin{equation*}
    \rho_{\infty} = e^{-\frac{1}{2} \beta \kappa x^2}.
\end{equation*}
It is known (see \cite[Theorem 4.2]{stochastics_greg}) that the eigenfunctions of the generator $\mathcal{L}^*u:= \kappa \frac{\partial  (xu)}{\partial x} + \frac{1}{\beta}\frac{\partial^2 u}{\partial x^2}$ are of the form
\begin{equation*}
    \psi_k(x) = \rho_{\infty}(x) \ts p_k(x),
    \quad \text{with }
    p_k(x) = H_k\qty(\sqrt{\tfrac{\kappa\beta}{2}}x),
\end{equation*}
where $H_k$ is the $k^{\text{th}}$ (physicist's) Hermite polynomial, with corresponding eigenvalue $\lambda_k = -\kappa \ts k$. Hermite polynomials are orthogonal with respect to the inner product $\langle f,g \rangle = \int f(x) \ts g(x) e^{-x^2} \,\mathrm{d}x$, i.e.,
\begin{equation*}
    \int H_r(x) H_q(x) e^{-x^2} \,\mathrm{d}x = 2^r \ts r! \ts \delta_{\{r=q\}}.
\end{equation*}
If the initial condition is written as $u(x,0)=\sum_{k=0}^\infty g_k \psi_k(x) $ with coefficients $g_k \in \mathbb{R}$, then the solution at time $t$ is $u(x,t) = \sum_{k=0}^\infty e^{-\kappa \ts k \ts t} g_k \ts \psi_k(x)$. Using Lemma \ref{lem:eigenoperators_linear}, we can construct the eigenoperators
\begin{equation*}
    \mathcal{E}_l(u(x,\cdot)) = \psi_l \int u(x,\cdot) H_l\qty(\sqrt{\tfrac{\kappa\beta}{2}}x) \, \mathrm{d}x.
\end{equation*}
More explicitly, using the orthogonality of the Hermite polynomials, we have
\begin{align*}
    \mathcal{E}_l(u(x,0)) &= \psi_l \int \sum_{k=0}^\infty g_k \ts \psi_k(x) H_l\qty(\sqrt{\tfrac{\kappa\beta}{2}}x) \, \mathrm{d}x = 2^l \ts l! \ts \psi_l \ts g_l \sqrt{\tfrac{2}{\beta \kappa}}
\end{align*}
and
\begin{align*}
    \mathcal{E}_l(u(x,t)) &= \psi_l \int \sum_{k=0}^\infty e^{-\kappa k t} \ts g_k \ts \psi_k(x)  H_l\qty(\sqrt{\tfrac{\kappa \beta}{2}}x) \, \mathrm{d}x = e^{-\kappa l t} 2^l \ts l! \ts \psi_l \ts g_l \sqrt{\tfrac{2}{\beta \kappa}}.
\end{align*}
Hence, it holds that
\begin{equation*}
    \boldsymbol{\mathscr{K}}^{t}  \mathcal{E}_l(u(x,0)) = \mathcal{E}_l(u(x,t)) =  e^{-\kappa l t} \ts \mathcal{E}_l(u(x, 0)).
\end{equation*}
Therefore, if $\mathbb{D}$ is the span of $\{\psi_k\}_{k=1,2,\dots}$, then the eigenoperators of $\boldsymbol{\mathscr{K}}^{t} $ are $\mathcal{E}_l$ with corresponding eigenvalues $e^{-\kappa l t}$. \exampleSymbol
\end{example}

The following example was inspired by \cite[Section 3.3]{generalised_edmd}.
\begin{example}[Eigenoperators of Burgers' equation]
Burgers' equation is given by
\begin{align*}
    \frac{\partial u}{\partial t} &= - u \frac{\partial u}{\partial x} + \nu \frac{\partial^2 u}{\partial x^2}, \quad x \in (-L,L), \\
    u(-L,t) &=0, \quad u(L,t) = 0, \quad u(x,0)=u_0(x),
\end{align*}
see, e.g., \cite{Burgers}. The solution of this equation is of the form
\begin{align*}
    u(x,t) &= -2 \ts \nu \frac{\frac{\partial \eta}{\partial x}}{ \eta},
\end{align*}
where $\eta$ solves
\begin{align*}
    \frac{\partial \eta}{\partial t} &= \nu \frac{ \partial^2 \eta}{\partial x^2}, \\
    \eta(x,0) &= e^{-\frac{1}{2 \nu} \int_{-L}^x u(\xi, 0) \, \mathrm{d}\xi}.
\end{align*}
The proof can be found in \cite{Burgers}. Let $\eta$ be of the form
\begin{equation*}
    \eta(x,t) = 1 + \frac{1}{2} \sum_{k \text{ even }} a_k \cos(\frac{k \pi x}{L} ) e^{- \nu t (k \pi/L)^2},
\end{equation*}
then
\begin{equation*}
    u(x,t)\!=\!- 2 \nu\frac{\frac{-1}{2}\!\sum\limits_{k \text{ even}} \!a_k (\frac{k \pi}{L}) \sin(\frac{k \pi x}{L} ) e^{-\nu t (k \pi/L)^2}}{1 + \frac{1}{2} \sum\limits_{k \text{ even}} \!a_k \cos(\frac{k \pi x}{L} ) e^{- \nu t (k \pi/L)^2}}.
\end{equation*}
Eigenoperators are given by
\begin{equation*}
    \mathcal{E}_l(u)\!=\!\cos(l \pi x/L)\!\int_{-L}^L\!e^{-\frac{1}{2 \nu}\!\int_{-L}^y\! u(\xi,t)\!\, \mathrm{d}\xi } \cos(l \pi y/L) \!\,\mathrm{d}y. \tag*{\exampleSymbol}
\end{equation*}
\end{example}

\section{Data-driven approximation of the Koopman superoperator}
\label{sec:estimating_the_generalized_propagator}

The goal of this section is to show how finite-dimensional approximations of the Koopman superoperator can be estimated from data.

\subsection{Training data}
\label{subsec:data}
Let $\tau$ be a fixed lag time. In what follows, we assume that we have training data of the form $\{(u_k, v_k)\}_{k=1}^m$, where $u_k = u(\cdot,t_k)$ for some time $t_k \ge 0$ and $v_k = \phi^{\tau}(u_k) = u(\cdot, t_k + \tau)$ is the corresponding evolved state. We call $(u_k, v_k)$ a data pair. The functions $u_k$ and $v_k$ could either be given by $m$ short simulations, i.e., we choose $m$ initial conditions $u_k$ and compute $v_k =  \phi^{\tau}(u_k)$, by one long simulation, i.e., $u_k = u(\ts\cdot\ts, (k-1) \tau)$ and $v_k = \phi^{\tau}(u_k) = u(\ts\cdot\ts, k \tau)$, or by a combination of these two strategies.

\subsection{Functional EDMD}
\label{subsec:dbEDMD_alg}

The Koopman superoperator is an infinite-dimensional object, hence in order to compute it numerically we need to project it onto a finite-dimensional space. This procedure is reminiscent of a Galerkin projection. Assume we have the data pairs of functions $\{(u_k,v_k)\}_{k=1}^m \in \mathbb{D}^2$ as defined above. Fixing the space of basis operators, we would like to project the Koopman superoperator onto $\mathbb{W}_n=\mspan\big\{W_i\big\}_{i=1}^n$. We define the projection operator $\boldsymbol{\mathscr{P}}_{n,m} \colon \mathbb{W} \rightarrow \mathbb{W}_n$ (over the given data pairs) by
\begin{equation}\label{eqn:projection_w_data}
    \boldsymbol{\mathscr{P}}_{n,m} \mathcal{W} = \argmin_{\widetilde{\mathcal{W}}\in \mathbb{W}_n} \frac{1}{m}\sum_{k=1}^m \| \mathcal{W}(u_k)-\widetilde{\mathcal{W}}(u_k) \|_{\Hh}^2,
\end{equation}
where $\mathcal{W} \in \mathbb{W}$. We can then define the projected Koopman superoperator as
\begin{equation}
    \label{eqn:projected_K}\boldsymbol{\mathscr{K}}_{n,m}^{\tau} = \boldsymbol{\mathscr{P}}_{n,m} \boldsymbol{\mathscr{K}}^{\tau}  |_{\mathbb{W}_n}.
\end{equation}
Note that $\boldsymbol{\mathscr{K}}^{\tau} $ is a linear superoperator with respect to the elements in $\mathbb{W}$, which implies that $\boldsymbol{\mathscr{K}}_{n,m}^{\tau}$ is also a linear superoperator. Any finite-dimensional linear map can be represented by a matrix. Our goal now is to estimate the matrix representation of the Koopman superoperator $\boldsymbol{\mathscr{K}}_{n,m}^{\tau} $ using functional data. The projected operator depends on the training data as we are using the projection defined in~\eqref{eqn:projection_w_data}. Let $W^{(n)} \colon \mathbb{D} \rightarrow \Hh^{ n \times 1}$ be defined by
\begin{equation}
\label{eqn:Wn}
    W^{(n)}(u)  = \begin{pmatrix}
    \mathcal{W}_1(u) \\ \mathcal{W}_2(u) \\
    \vdots \\
    \mathcal{W}_n(u)
\end{pmatrix}
\end{equation} and let $\alpha \in \mathbb{R}^{n \times 1}$. The matrix representation $K_{n,m}^{\tau} \in \mathbb{R}^{n \times n}$ of the operator $\boldsymbol{\mathscr{K}}_{n,m}^{\tau}$ is defined by
\begin{equation*}
    \boldsymbol{\mathscr{K}}_{n,m}^{\tau} (W^{(n)}(u_k)^{\top} \alpha) = (W^{(n)}(u_k))^{\top} K_{n,m}^{\tau} \alpha.
\end{equation*} We note that throughout this paper, multiplication of elements of $\mathbb{H}^{n_1 \times n_2}$ and $\mathbb{R}^{n_2 \times n_3}$ (or $\mathbb{C}^{n_2 \times n_3}$) is just a generalization of matrix-matrix multiplication. To simplify the derivations, we introduce the following notation: Let the matrices $W_u \in \Hh^{n \times m}$ and $W_v \in \Hh^{n \times m}$ be defined as
\begin{equation}
\label{eqn:X_Y_matrices}
\begin{aligned}
    W_u &= \begin{pmatrix}
\mathcal{W}_1(u_1) & \mathcal{W}_1(u_2)& \cdots & \mathcal{W}_1(u_m) \\
\mathcal{W}_2(u_1) & \mathcal{W}_2(u_2)& \cdots & \mathcal{W}_2(u_m) \\
\vdots & \vdots &\ddots & \vdots \\
\mathcal{W}_n(u_1) & \mathcal{W}_n(u_2)& \cdots & \mathcal{W}_n(u_m) 
\end{pmatrix},\\ 
W_v &=  \begin{pmatrix}
\mathcal{W}_1(v_1) & \mathcal{W}_1(v_2)& \cdots & \mathcal{W}_1(v_m) \\
\mathcal{W}_2(v_1) & \mathcal{W}_2(v_2)& \cdots & \mathcal{W}_2(v_m) \\
\vdots & \vdots &\ddots & \vdots \\
\mathcal{W}_n(v_1) & \mathcal{W}_n(v_2)& \cdots & \mathcal{W}_n(v_m)
\end{pmatrix}.
\end{aligned}
\end{equation} Additionally, we define the $\Hh$-Frobenius norm as $\| \mathbf{A} \|_{FH}  = (\sum_{i=1}^n \sum_{j=1}^m \| \mathbf{A}_{ij} \|_{\Hh}^2)^{1/2}$ for $\mathbf{A} \in \Hh^{n \times m}$. The following lemma aims to formulate a minimization problem, whose solution is the matrix representation $K_{n,m}^{\tau}$ of the operator $\boldsymbol{\mathscr{K}}_{n,m}^{\tau}$.

\begin{lemma} \label{lem:K_min_problem}
The matrix representation $K_{n,m}^{\tau}$ of the operator $\boldsymbol{\mathscr{K}}_{n,m}^{\tau}$ solves the minimization problem
\begin{equation*}
    K^{\tau}_{n,m} = \argmin_{K \in \mathbb{R}^{n \times n}} \| W_v - K^\top W_u \|^2_{FH},
\end{equation*}
where $W_u$ and $W_v$ are as defined in \eqref{eqn:X_Y_matrices}.
\begin{proof}
The operator $\boldsymbol{\mathscr{K}}_{n, m}^\tau$ by definition minimizes
\begin{equation*}
    \sum_{i=1}^n \sum_{k=1}^m \norm{(\boldsymbol{\mathscr{K}}_{n, m}^\tau \mathcal{W}_i)(u_k) - (\boldsymbol{\mathscr{K}}^\tau \mathcal{W}_i)(u_k)}_\mathbb{H}^2,
\end{equation*}
which can be written as
\begin{equation*}
\begin{aligned}
    \sum_{i=1}^n \sum_{k=1}^m \norm{(\boldsymbol{\mathscr{K}}_{n, m}^\tau (W^{(n)}(u_k)^{\top}e_i) - \mathcal{W}_i(\phi^\tau(u_k))}_\mathbb{H}^2 = \sum_{i=1}^n \sum_{k=1}^m \norm{ W^{(n)}(u_k)^{\top}(K_{n,m}^\tau \ts e_i) - \mathcal{W}_i(v_k)}_\mathbb{H}^2.
\end{aligned}
\end{equation*}
Therefore, we want find the matrix $ K_{n,m}^\tau $ that solves the minimization problem
\begin{align*}
    K^{\tau}_{n,m} &= \argmin_{K \in \mathbb{R}^{n \times n}} \sum_{i=1}^n \sum_{k=1}^m \norm{ (W^{(n)}(u_k))^{\top}(K \ts e_i) - \mathcal{W}_i(v_k)}_\mathbb{H}^2 = \argmin_{K \in \mathbb{R}^{n \times n}} \sum_{i=1}^n \sum_{k=1}^m \norm{(W^{(n)}(u_k))^{\top}c^{(i)} -  \mathcal{W}_i(v_k)}_\mathbb{H}^2,
\end{align*}
where $ c^{(i)} $ is the $ i $th column of $ K$. Note that
\begin{align*}
    W^{(n)}(u_k)^{\top}(c^{(i)}) \! -\! \mathcal{W}_i(v_k)
        &= \sum_{j=1}^n c^{(i)}_j \mathcal{W}_j(u_k) \! -\! \mathcal{W}_i(v_k) = \sum_{j=1}^n K_{ji} \big[W_u\big]_{jk}\! -\!\big[W_v\big]_{ik} = \big[K^{\top} W_u\ts \big]_{ik}\! -\! \big[W_v\big]_{ik}.
\end{align*}
Therefore, by plugging this into the above expression, we get
\begin{equation*}
\begin{aligned}
    K^{\tau}_{n,m} &= \argmin_{K \in \mathbb{R}^{n \times n}} \sum_{i=1}^n \sum_{k=1}^m \norm{\big[K^{\top} W_u\ts \big]_{ik} - \big[W_v\big]_{ik}}_\mathbb{H}^2 = \argmin_{K \in \mathbb{R}^{n \times n}} \| W_v - K^{\top} W_u \|^2_{FH}. 
    \end{aligned}
\end{equation*}
\end{proof}
\end{lemma}

\begin{definition}
Let $A, B \in \Hh^{n \times m}$. We define the function $\mathcal{G} \colon \Hh^{n \times m} \times \Hh^{n \times m} \rightarrow \mathbb{R}^{n \times n}$ that maps two matrices of functions contained in $\Hh$ to a matrix of $\Hh$-inner products by
\begin{equation*}
    [\mathcal{G}(\mathbf{A}, \mathbf{B})]_{ij} = \sum_{k=1}^{m} \langle \mathbf{A}_{ik},  \mathbf{B}_{jk} \rangle_{\Hh}.
\end{equation*}
\end{definition}

For $P \in \mathbb{C}^{n \times n}$, we claim that
\begin{equation*}
    \mathcal{G}(\mathbf{A}, P\mathbf{B} ) \!= \!\mathcal{G}(\mathbf{A}, \mathbf{B}) \overline{P}^{\top} \text{, } \mathcal{G}(P\mathbf{A}, \mathbf{B}) \!= \!P\mathcal{G}(\mathbf{A}, \mathbf{B}),
\end{equation*}
where $ \overline{P} $ denotes the complex conjugate of $ P $. To prove this, we compute
\begin{align*}
    [\mathcal{G}(\mathbf{A}, P\mathbf{B} )]_{ij} &= \sum_{k=1}^m \langle \mathbf{A}_{ik}, [P \mathbf{B}]_{jk} \rangle_{\Hh}
    = \sum_{k=1}^m \langle \mathbf{A}_{ik}, \sum_{l=1}^n P_{jl} \mathbf{B}_{lk} \rangle_{\Hh} = \sum_{k=1}^m \sum_{l=1}^n \langle \mathbf{A}_{ik},  \mathbf{B}_{lk}  \rangle_{\Hh} \ts \overline{P}_{jl}
    \\&= \sum_{l=1}^n \mathcal{G}(\mathbf{A},\mathbf{B})_{il} \overline{P}^{\top}_{lj}
    = [\mathcal{G}(\mathbf{A}, \mathbf{B}) \overline{P}^{\top}]_{ij}.
\end{align*}
The latter property can be shown following similar steps. As mentioned at the beginning of this subsection, we aim to compute the projected (onto a finite-dimensional space spanned by basis operators) Koopman superoperator, as defined in \eqref{eqn:projected_K}, using functional data.

\begin{theorem} \label{thm:Knm_matrices}
Given training data $\{(u_k,v_k)\}_{k=1}^m$, let $W_u$ and $W_v$ be as defined in \eqref{eqn:X_Y_matrices}. Furthermore, assume that the matrix $\mathcal{G}(W_u, W_u)$ is invertible. The minimizer $K_{n,m}^{\tau}$ of $J(K) := \| W_v - K^{\top} W_u \|^2_{FH}$, i.e.,
\begin{equation*}
    K_{n,m}^{\tau} := \argmin_{K \in \mathbb{R}^{n \times n}} J(K),
\end{equation*}
is $K_{n,m}^{\tau} = \mathcal{G} (W_u, W_u)^{-1} \mathcal{G} (W_u, W_v)$.
\end{theorem}

\begin{proof}
We first rewrite the objective function as
\begin{align*}
    J(K) &= \| W_v - K^{\top} W_u \|^2_{FH} = \tr(\mathcal{G}( W_v - K^{\top} W_u),(W_v - K^{\top} W_u)) \\
       &= \tr(\mathcal{G}(W_v , W_v )) - \tr(\mathcal{G}(W_v, K^{\top} W_u )) - \tr(\mathcal{G}(K^{\top} W_u,W_v))\!+\! \tr(\mathcal{G}( K^{\top} W_u, K^{\top} W_u )).
\end{align*}
Using \cite[Section 2.5]{matrix_cookbook} and the properties of the trace, the derivative of $J(K)$ is
\begin{align*}
    \frac{\partial J(K)}{\partial K}
    &= - 2 \ts \mathcal{G}( W_u, W_v) + 2 \ts \mathcal{G}( W_u, W_u ) K.
\end{align*}
Then, using the first order optimality condition, we get
\begin{equation*}
\begin{aligned}
    \left. \frac{\partial J(K)} {\partial K} \right|_{K=K_{n,m}^{\tau}}  \!\!\! &= \!0\! \implies \! \ \mathcal{G} ( W_u,W_u) K_{n,m}^{\tau} - \mathcal{G}(W_u, W_v ) \!= \!0.
    \end{aligned}
\end{equation*}
Therefore, using the assumption that $\mathcal{G}(W_u, W_u)$ is invertible,
\begin{equation*}
    K_{n,m}^{\tau} = \mathcal{G}(W_u, W_u)^{-1} \mathcal{G} ( W_u, W_v). 
\end{equation*}
\end{proof}

We remark that if $\mathcal{G}(W_u, W_u)$ is not invertible, we can use the Moore--Penrose pseudoinverse instead. From now on, we use the notation
\begin{equation}
\label{eqn:Knm_hat_Cuu_hat_Cuv}
\begin{aligned}
    K_{n,m}^{\tau} &= \widehat{C}_{uu}^{-1} \widehat{C}_{uv},\\ \widehat{C}_{uu} := \frac{1}{m}\mathcal{G} (W_u, W_u),& \quad \widehat{C}_{uv} := \frac{1}{m}\mathcal{G} (W_u, W_v),
    \end{aligned}
\end{equation}
i.e.,
\begin{equation*}
\begin{aligned}
    \big[\widehat{C}_{uu}\big]_{ij} &= \frac{1}{m}\sum_{k=1}^m \langle \mathcal{W}_i(u_k), \mathcal{W}_j(u_k) \rangle_{\Hh},
    \quad \big[\widehat{C}_{uv}\big]_{ij} &= \frac{1}{m}\sum_{k=1}^m \langle \mathcal{W}_i(u_k), \mathcal{W}_j(v_k) \rangle_{\Hh}.
    \end{aligned}
\end{equation*}
We call the method for estimating the matrix representation of the projected Koopman superoperator from data functional EDMD. The overall approach is summarized in Algorithm~\ref{alg:cap}.

\begin{algorithm}
\caption{Functional EDMD}\label{alg:cap}
\begin{algorithmic}[1]
\Require Training data $\big\{(u_k,v_k)\big\}_{k=1}^m$ and basis operators $\big\{\mathcal{W}_i\big\}_{i=1}^n$.
\State Construct $W_u$ and $W_v$ as defined in \eqref{eqn:X_Y_matrices}.
\State Compute the matrices $\widehat{C}_{uu} = \frac{1}{m}\mathcal{G} (W_u, W_u)$ and $\widehat{C}_{uv} = \frac{1}{m}\mathcal{G} (W_u, W_v)$.
\\
\Return $K_{n,m}^{\tau} = \widehat{C}_{uu}^{-1} \ts \widehat{C}_{uv}$.
\end{algorithmic}
\end{algorithm}

\begin{remark}
The optimal choice of basis operators $\{\mathcal{W}_i\}_{i=1}^n$ is typically not known, hence we choose $n$ large enough (or make an educated guess if information about the underlying physical system is available).
\end{remark}

\subsection{Convergence analysis}

In order to derive the matrix representation of the projected Koopman superoperator in the infinite data limit, we require additional assumptions. In what follows, $\mathbf{Q}$ denotes the measure over the functions in $\mathbb{D}$ as defined in Appendix~\ref{app:distrHh}.

Recall that $K_{n,m}^{\tau}$ is the matrix representation of $\boldsymbol{\mathscr{K}}_{n,m}^{\tau}$, but the projection was defined with respect to the available training data pairs. By changing the number of data pairs $m$, we are redefining the projection and thus the projected operator. We define the projection operator $\boldsymbol{\mathscr{P}}_n \colon \mathbb{W} \rightarrow \mathbb{W}_n$ for infinitely many data pairs by
\begin{equation*}
    \boldsymbol{\mathscr{P}}_n \mathcal{W} = \argmin_{\widetilde{\mathcal{W}}\in \mathbb{W}_n} \int \| \mathcal{W}(u)-\widetilde{\mathcal{W}}(u) \|_{\Hh}^2 \,\mathrm{d} \mathbf{Q}(u).
\end{equation*}
Consequently, the projected Koopman superoperator for infinitely many data pairs is
\begin{equation*}
\boldsymbol{\mathscr{K}}_n^{\tau} = \boldsymbol{\mathscr{P}}_n \boldsymbol{\mathscr{K}}^{\tau}  |_{\mathbb{W}_n}.
\end{equation*}
 
\begin{lemma} \label{lem:K_n}
Let
\begin{equation*}
\begin{aligned}
    \big[C_{uu}\big]_{ij} &= \int \langle\mathcal{W}_i(u), \mathcal{W}_j(u)\rangle_{\Hh} \,\mathrm{d}\mathbf{Q}(u) \text{ and } 
    \big[C_{uv}\big]_{ij} = \int \langle \mathcal{W}_i(u), \mathcal{W}_j(\phi^{\tau}(u)) \rangle_{\Hh} \,\mathrm{d}\mathbf{Q}(u).
\end{aligned}
\end{equation*}
Assuming the matrix $C_{uu}$ is invertible, the matrix representation $K_n^{\tau}$ of the superoperator $\boldsymbol{\mathscr{K}}_n^{\tau}$ is given by
\begin{equation*}
    K_n^{\tau} = C_{uu}^{-1} \ts C_{uv}.
\end{equation*}
\end{lemma}

\begin{proof}
The superoperator $\boldsymbol{\mathscr{K}}_n^{\tau}$ minimizes by definition
\begin{equation*}
    \sum_{i=1}^n \int \| \boldsymbol{\mathscr{K}}_n^{\tau} \mathcal{W}_i(u) - \boldsymbol{\mathscr{K}}^{\tau} \mathcal{W}_i(u)\|_{\Hh}^2 \,\mathrm{d}\mathbf{Q}(u).
\end{equation*}
Hence, its matrix representation $K_n^{\tau}$ solves the minimization problem
\begin{equation*}
    K_n^{\tau} = \argmin_{K \in \mathbb{R}^{n \times n}} \sum_{i=1}^n \int   \| \sum_{j=1}^n K_{ji} \mathcal{W}_j(u) - \mathcal{W}_i(\phi^{\tau} (u))\|_{\Hh}^2 \,\mathrm{d}\mathbf{Q}(u) := \argmin_{K \in \mathbb{R}^{n \times n}} J(K).
\end{equation*}
Using the notation $W^{(n)}$ as in \eqref{eqn:Wn}, $J(K)$ can be rewritten as
\begin{align*}
    J(K) & = \int \tr\qty(\mathcal{G}\qty(K^{\top} W^{(n)}(u) - W^{(n)} (\phi^{\tau}(u)),(K^{\top} W^{(n)}(u) - W^{(n)} (\phi^{\tau}(u))))) \,\mathrm{d}\mathbf{Q}(u)
\end{align*}
and its derivative with respect to $K$ is
\begin{align*}
    \frac{\partial J}{\partial K}
     &= \int 2 K ^{\top} \mathcal{G}(W^{(n)}(u),W^{(n)}(u)) - 2 \ts \mathcal{G}(W^{(n)}(u),W^{(n)}(\phi^{\tau}(u)))^{\top}  \,\mathrm{d}\mathbf{Q}(u)
     \\ &= 2 K^{\top} C_{uu} - 2 C_{uv}^{\top}.
\end{align*}
Enforcing first order optimality conditions gives
\begin{equation*}
    \left. \frac{\partial J} {\partial K} \right|_{K=K_{n}^{\tau}}  = 0 \implies 2 (K_n^{\tau})^{\top}C_{uu} - 2 \ts C_{uv}^{\top}= 0
\end{equation*}
and therefore $ K_n^{\tau} = C_{uu}^{-1} \ts C_{uv} $.
\end{proof}
 
We now show that $K_{n,m}^{\tau}$ converges to the best approximation of the Koopman superoperator projected onto the finite-dimensional subspace $\mathbb{W}_n$ as $m \rightarrow \infty$. Some ideas of the following proof were motivated by \cite[Lemma 5.4]{llamazares2024data}.

\begin{theorem} \label{thm:convergence}
Assume the matrices $\widehat{C}_{uu}$ and $C_{uu}$ are invertible. Let $u_1, u_2, \dots, u_m$ be i.i.d.\ samples from~$\mathbf{Q}$, then $K_{n,m}^{\tau}$ converges to $K_n^{\tau}$, i.e.,
\begin{equation*}
    \lim_{m \rightarrow \infty} \| K_n^{\tau} - K_{n,m}^{\tau} \|_F = 0,
\end{equation*}
where the convergence is $\mathbf{Q}$-almost surely.
\end{theorem}

\begin{proof}
Using the triangle inequality, we have
\begin{align*}
    \| K_n^{\tau} - K_{n,m}^{\tau} \|_F &\!=\! \left\| C_{uu}^{-1} C_{uv} -  \widehat{C}_{uu}^{-1}  \widehat{C}_{uv}   \right\|_F \!\leq\! \underbrace{\left\| C_{uu}^{-1} C_{uv} -  \widehat{C}_{uu}^{-1} C_{uv}\right\|_{F}}_{I_1}  +
    \underbrace{\left\| \widehat{C}_{uu}^{-1} C_{uv} -  \widehat{C}_{uu}^{-1}  \widehat{C}_{uv} \right\|_F}_{I_2}.
\end{align*}
For the first term, we obtain
\begin{equation*}
    I_1 \leq \left\| C_{uu}^{-1}  -  \widehat{C}_{uu}^{-1} \right\|_{F}  \left\|C_{uv}\right\|_F.
\end{equation*}
It holds that $\lim_{m \rightarrow \infty} \widehat{C}_{uu} = C_{uu}$.
Let $E_m = C_{uu} - \widehat{C}_{uu}$. Since $\|C_{uu}^{-1}\|_F$ is bounded, it follows that
$\|C_{uu}^{-1} E_m \|_F \leq \| C_{uu}^{-1} \|_F \| E_m \|_F < 1$.
Using a Neumann series expansion, we have
\begin{align*}
    \left\| C_{uu}^{-1}  -  \widehat{C}_{uu}^{-1} \right\|_{F}
    &= \| C_{uu}^{-1} - (C_{uu}-E_m)^{-1} \|_F = \| C_{uu}^{-1} - (I - C_{uu}^{-1}E_m)^{-1}C_{uu}^{-1} \|_F\\
    &= \| C_{uu}^{-1} - \sum_{s=0}^{\infty}(C_{uu}^{-1}E_m)^s C_{uu}^{-1} \|_F =  \left\| \sum_{s=1}^{\infty}(C_{uu}^{-1}E_m)^s C_{uu}^{-1} \right\|_F\\
    &\leq \| C_{uu}^{-1}\|_F^2 \|E_m\|_F + \mathcal{O}(\|E_m\|_F^2).
\end{align*}
Hence, $\| C_{uu}^{-1} - \widehat{C}_{uu}^{-1} \|_{F}  \rightarrow 0$ almost surely as $m \rightarrow \infty$. Since $\|C_{uv}\|_F$ is bounded, this implies that $I_1 \rightarrow 0$ as $m \rightarrow \infty$. Now considering $I_2$, we have
\begin{equation*}
 I_2 \leq
    \left\| \widehat{C}_{uu}^{-1} \right\|_F \left\| C_{uv} -  \widehat{C}_{uv}  \right\|_F.
\end{equation*}
We see that $\lim_{m \rightarrow \infty} \widehat{C}_{uv} = C_{uv}$ and that $\|\widehat{C}_{uu}^{-1} \|_F$ is bounded because
\begin{align*}
    \left\|\widehat{C}_{uu}^{-1} \right\|_F &\leq \left\|\widehat{C}_{uu}^{-1} - C_{uu}^{-1} + C_{uu}^{-1} \right\|_F \leq \left\|\widehat{C}_{uu}^{-1} - C_{uu}^{-1} \right\|_F + \| C_{uu}^{-1} \|_F \\
    &\leq\| C_{uu}^{-1}\|_F^2 \ts \|E_m\|_F +\!\mathcal{O}(\|E_m\|_F^2)+\!\| C_{uu}^{-1} \|_F.
\end{align*}
Therefore, $I_2 \rightarrow 0$ as $m \rightarrow \infty$, which completes the proof.
\end{proof}

\subsection{Estimating eigenoperators}
\label{subsec:eigenoperators}

In this subsection we estimate the eigenoperators of the projected Koopman superoperator. As $K_{n,m}^{\tau} \in \mathbb{R}^{n \times n}$, the eigendecomposition of the matrix gives us (right) eigenvectors $\{ \nu_i\}_{i=1}^n$, $\nu_i \in \mathbb{C}^n$, and eigenvalues $\{\lambda_i\}_{i=1}^n$, $\lambda_i \in \mathbb{C}$. The eigenvalues of the superoperator $\boldsymbol{\mathscr{K}}_{n,m}^{\tau}$ are $\{\lambda_i\}_{i=1}^n$ and the corresponding eigenoperators $ \mathcal{E}_i$ are defined by
\begin{equation*}
    \mathcal{E}_i = \sum_{j=1}^n (\nu_i)_j \ts \mathcal{W}_j.
\end{equation*}
It then holds that $\boldsymbol{\mathscr{K}}_{n,m}^{\tau} \mathcal{E}_i (u_k) \approx \lambda_i \ts \mathcal{E}_i(u_k)$ for all $u_k$ in the training data. The interpretation of $\nu_i$ is that it indicates the strength of each of the operators $\{ \mathcal{W}_j\}_{j=1}^n$ for each eigenvalue $\lambda_i$. For the sake of consistency we normalize each $\nu_i$ such that $\|\nu_i \|_1 = 1$. In order to visualize $ \mathcal{E}_i$, we plot $(\nu_i)_j$ corresponding to each of the basis operators $\mathcal{W}_j$. The proof of \cite[Theorem 6.1]{llamazares2024data} can be extended to show that the spectral information of $K_{n,m}^{\tau}$ \eqref{eqn:Knm_hat_Cuu_hat_Cuv} converges to that of $K_{n}^{\tau}$.

We use the heat equation throughout the rest of this section to illustrate the applications of functional EDMD. 

\begin{example}[Eigenoperators of the heat equation] \label{ex:heat}
We consider the one-dimensional heat equation
\begin{equation}
\label{eq:heat_}
    \frac{\partial u}{\partial t} = D \frac{\partial^2 u}{\partial x^2}
\end{equation}
on the domain $[0,2L]$ and enforce homogeneous Dirichlet boundary conditions. Let $\mathbb{D}$ contain only odd periodic functions. Hence, any $u \in \mathbb{D}$ can be written as a series expansion of sine functions. The eigenfunctions of the eigenproblem
\begin{equation*}
    D \frac{\partial^2 \psi}{\partial x^2} = \lambda \psi
\end{equation*}
are $\psi_k = \sin\big(\frac{k \pi x}{L}\big)$, with eigenvalues $\lambda_k = -D\big(\frac{k \pi}{L}\big)^2$ for $k \in \mathbb{N}$. It is known that $\{\psi_k\}_{k=1,2,\dots}$ are orthogonal, i.e.,
\[ \int_{0}^{2L} \psi_i(x) \ts \psi_j(x) \, dx = L \delta_{ij}. \] Let $g_k \in \mathbb{R}$, then
\begin{equation*}
\begin{aligned}
    u(x,0) = \sum_{k=0}^\infty g_k \ts \psi_k(x)\! &\!\implies\!\! u(x,t) = \sum_{k=0}^\infty e^{-D \big(\frac{k \pi}{L}\big)^2 t} \ts g_k \ts \psi_k(x).
    \end{aligned}
\end{equation*}
Thus, for any $\mathcal{W} \in \mathbb{W}$ it holds
\begin{equation*}
    \boldsymbol{\mathscr{K}}^{t} \mathcal{W} \qty(\sum_{k=0}^\infty g_k \ts \psi_k) = \mathcal{W} \qty(\sum_{k=0}^\infty e^{-D \big(\frac{k \pi}{L}\big)^2 t} g_k \ts \psi_k).
\end{equation*}
By applying Lemma~\ref{lem:eigenoperators_linear}, we know that $\mathcal{E}_l (u) = \psi_l \int_{0}^{2L} u(x, \cdot) \psi_l(x) \, \mathrm{d}x $, for $l \in \mathbb{N}$, are eigenoperators. More specifically, given an initial condition $ u(x,0) = \sum_{k=0}^\infty g_k \ts \psi_k(x) $, the Koopman superoperator acts on $\mathcal{E}_l$ in the following way
\begin{align*}
    \boldsymbol{\mathscr{K}}^{t}  \mathcal{E}_l(u)
        &= \boldsymbol{\mathscr{K}}^{t} \mathcal{E}_l \qty(\sum_{k=0}^\infty g_k \psi_k)
        = \mathcal{E}_l \qty(\sum_{k=0}^\infty e^{-D \big(\frac{k \pi}{L}\big)^2 t} g_k \ts \psi_k)
        = L \ts e^{-D \big(\frac{l \pi}{L}\big)^2 t} g_l \ts \psi_l.
\end{align*}
We also have $\mathcal{E}_l(u(x,0)) = \mathcal{E}_l (\sum_{k=0}^\infty g_k \psi_k)  =  L \ts g_l \ts \psi_l$. Therefore, $\mathcal{E}_l$ is an  eigenoperator of $\boldsymbol{\mathscr{K}}^{t} $ since
\begin{equation*}
    \boldsymbol{\mathscr{K}}^{t} \mathcal{E}_l(u) = \mathcal{E}_l (\phi^t(u)) = \lambda_l \ts \mathcal{E}_l (u),
\end{equation*}
with eigenvalue $\lambda_l = e^{-D \big(\frac{l \pi}{L}\big)^2 t} $.

\begin{figure*}[t]
    \centering
    \begin{subfigure}[c]{0.48\textwidth}
        \centering
        \includegraphics[width=\linewidth]{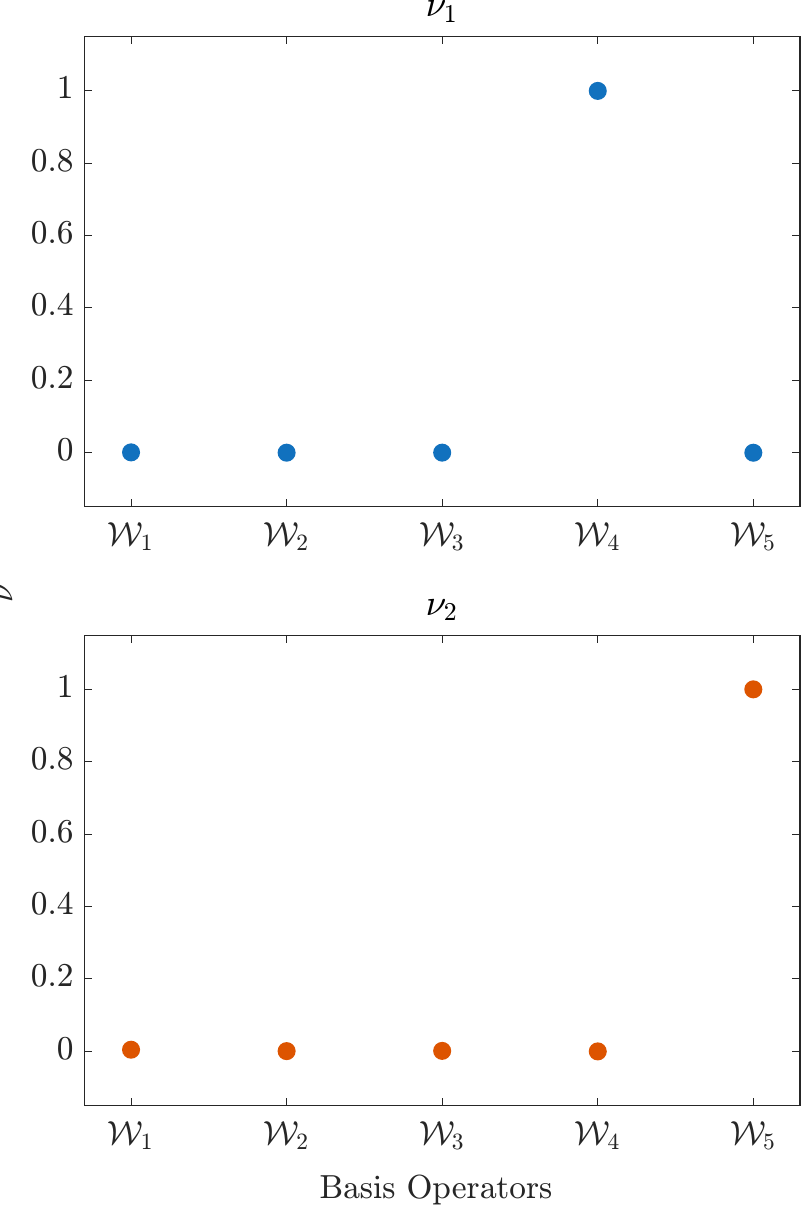}
        \caption{Eigenoperators}
        \label{fig:heat_eigenoperators}
    \end{subfigure}
    \hfill
    \begin{minipage}[c]{0.48\textwidth}
        \centering
        \begin{subfigure}[t]{\linewidth}
            \centering
            \includegraphics[width=0.87\linewidth]{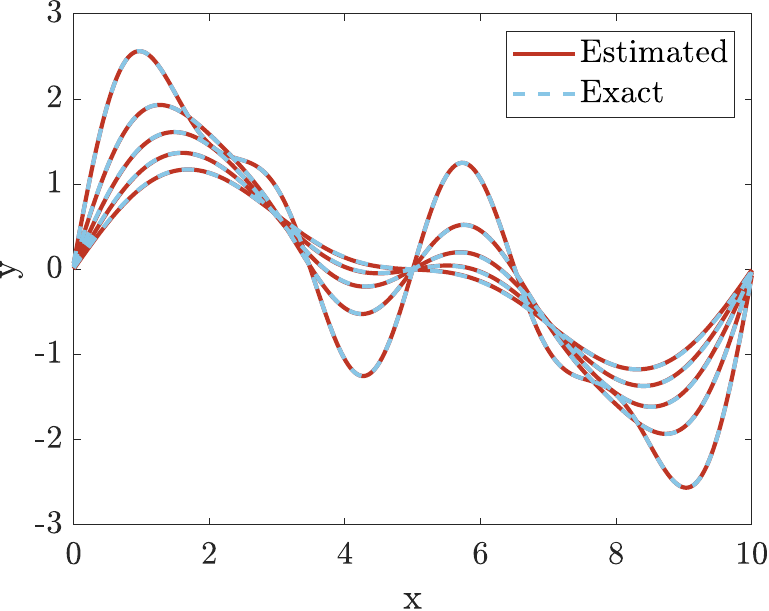}
            \caption{Predictions}
            \label{fig:heat_predictions}
        \end{subfigure}
        \hspace*{0.08cm}
        \begin{subfigure}{\linewidth}
            \centering
            \includegraphics[width=\linewidth]{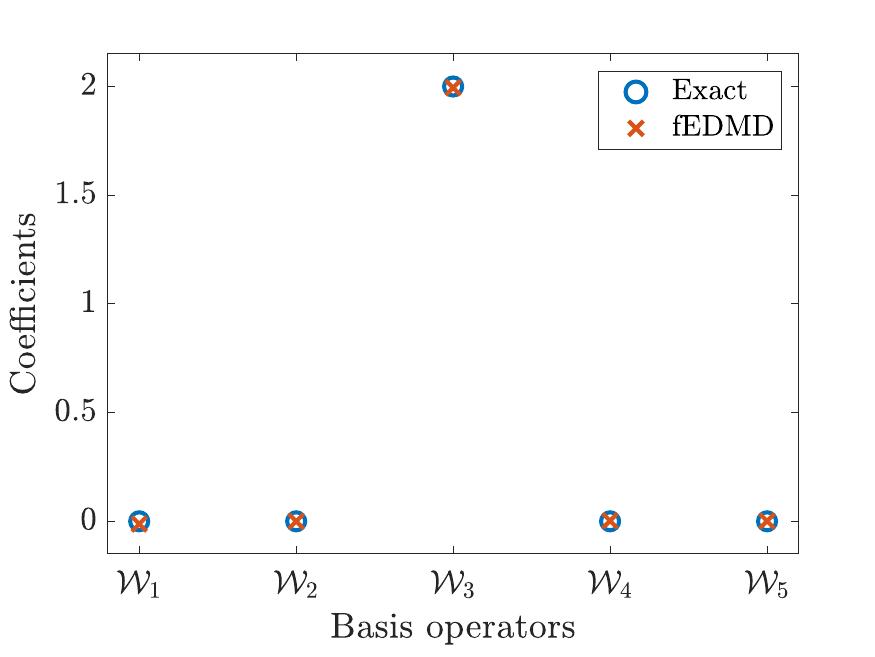}
            \caption{System identification}
            \label{fig:heat_system_identification}
        \end{subfigure}
    \end{minipage}
  \caption{The plots here concern the heat equation with (a) the plot of the coefficients of the eigenoperators of the Koopman superoperator. More specifically, each eigenoperator is depicted with a different color. The $x$-axis represents the basis operators $\mathcal{W}_j$ the $y$-axis corresponds to the coefficient $(\nu_i)_j$ for each eigenoperator $\mathcal{E}_i$. The plot (b) depicts the predicted solution of the heat equation (in red) and the true solution (in blue) at different times $t$, at $t=0$, $0.1$, $0.2$, $0.3$ and $0.4$. The last plot (c) shows the estimated coefficients of the terms of the heat equation using the system identification procedure.}
\label{fig:heat}
\end{figure*}

We apply functional EDMD to the one-dimensional heat equation, choosing the parameters $D=2$ and $L=5$. We generate 20 solutions of the PDE with different initial conditions of the form
\begin{equation*}
    u(x,0) = a_0 \sin(\tfrac{b_0 \ts \pi \ts x}{5}) + a_1 \sin(\tfrac{b_1 \ts \pi \ts x}{5}) + a_2 \sin(\tfrac{b_2 \ts \pi \ts x}{5}),
\end{equation*}
where $a_0, a_1, a_2 \sim \operatorname{Unif}[0.1,1.5]$ and $b_0, b_1, b_2$ are uniformly sampled random integers between one and five. Each simulation contains $24$ snapshots with lag time $\tau=0.02$, i.e., $23$ data pairs. Inspired by the aforementioned discussion on eigenoperators, we choose the basis operators
\begin{align*}
    \mathcal{W}_1(u)&=u,&  \mathcal{W}_2(u) &= \frac{\partial u}{\partial x},&   \mathcal{W}_3(u) &= \frac{\partial^2 u}{\partial x^2}, \\ \mathcal{W}_4(u) &= \sin(\tfrac{\pi x}{5}) \int_0^{10} \sin(\tfrac{\pi y}{5})u(y) \,\mathrm{d}y,& \mathcal{W}_5(u) &= \sin(\tfrac{2 \pi x}{5}) \int_0^{10} \sin(\tfrac{2 \pi y}{5})u(y) \,\mathrm{d}y.& &
\end{align*}
Two of the estimated eigenoperators are exactly equal to $\mathcal{E}_1 = \mathcal{W}_4$ and $\mathcal{E}_2 =\mathcal{W}_5$. These results are depicted in Figure \ref{fig:heat_eigenoperators}. The eigenvalues corresponding to the two aforementioned eigenoperators are $\widehat{\lambda}_1 \approx 0.984$, and $\widehat{\lambda}_2 \approx 0.939$. The analytically computed eigenvalues for $n=1$ and $n=2$ are $\lambda_1 \approx 0.984$ and $\lambda_2 \approx 0.939$. It is clear that the first two estimated eigenvalues match the analytical eigenvalues $\lambda_1 \approx \widehat{\lambda}_1$ and  $\lambda_2 \approx \widehat{\lambda}_2$. The interpretation of the other estimated eigenoperators is unclear. \exampleSymbol
\end{example}

\subsection{Forecasting}
\label{subsec:predicition}

The system state at future times can be obtained by evolving the full state observable \cite{Koopmanism} through the Koopman superoperator. The full state observable, in our case, is a linear combination of eigenoperators that enable us to reconstruct the state of the system. More specifically, the aim is to write $u$ in terms of eigenoperators evaluated at $u$ (this is the full state observable). Suppose the estimated eigenoperators of $\boldsymbol{\mathscr{K}}_{n,m}^{\tau}$ are $\{ \mathcal{E}_1, \mathcal{E}_2, \dots,  \mathcal{E}_n\}$. In what follows, we assume that $\mathcal{W}_l(u)=u$ for some $ 1 \leq l \leq n$ is the identity operator, and further that $\mathcal{W}_l$ is contained in the span of the $ \mathcal{E}_i$. The full state observable can then be written as
\begin{equation*}
    u = \mathcal{W}_l(u) = \sum_{i=1}^n \gamma_i \ts \mathcal{E}_i(u)
\end{equation*}
for some coefficients $\gamma_i \in \mathbb{C}$. We call the parameters $\gamma_i$ the eigenmodes. The evolution of $u$ is hence described by
\begin{equation*}
\begin{aligned}
    \phi^{\tau}(u) &= \mathcal{W}_l(\phi^{\tau}(u)) \approx \boldsymbol{\mathscr{K}}_{n,m}^{\tau} \mathcal{W}_l(u) \\&= \sum_{i=1}^n \gamma_i \ts \boldsymbol{\mathscr{K}}_{n,m}^{\tau}  \mathcal{E}_i(u) = \sum_{i=1}^n \gamma_i \ts \lambda_i \ts \mathcal{E}_i(u),
    \end{aligned}
\end{equation*}
assuming that $\boldsymbol{\mathscr{K}}^{\tau} \mathcal{W}_l \in \mathbb{W}_n$. Therefore, the prediction of a system can be performed using the eigenvalues, eigenoperators, and eigenmodes of the Koopman superoperator.

The eigenmodes can be computed as follows: We have $\mathcal{W}_l = e_l^{\top} W^{(n)}$, where $e_l \in \mathbb{R}^n$ is the $l$th unit vector. Now, let the eigenvectors be $\{\nu_1, \nu_2, \cdots, \nu_n\}$, with $\nu_i \in \mathbb{C}^n$, such that $ \mathcal{E}_i = \sum_{j=1}^n (\nu_i)_j \mathcal{W}_j$. We define the matrix $V \in \mathbb{C}^{n \times n}$ by
\begin{equation*}
    V = \begin{pmatrix}
        \nu_1 & \nu_2 & \hdots & \nu_n
    \end{pmatrix}
\end{equation*}
and the vector of eigenoperators $\mathcal{E}^{(n)}$ by
\begin{equation*}
    \mathcal{E}^{(n)} = \begin{pmatrix}
     \mathcal{E}_1 \\ \mathcal{E}_2 \\ \vdots \\  \mathcal{E}_n
    \end{pmatrix}.
\end{equation*}
We have that $\mathcal{E}^{(n)} = V^{\top} W^{(n)}$. Therefore, $W^{(n)} = (V^{-1})^{\top} \mathcal{E}^{(n)}$. We write
\begin{equation*}
    \mathcal{W}_l = e_l^{\top} W^{(n)} = e_l^{\top} (V^{-1})^{\top} \mathcal{E}^{(n)} = (V^{-1} e_l)^{\top} \mathcal{E}^{(n)},
\end{equation*}
hence the eigenmodes are $\gamma_k = [V^{-1}e_l]_k$.

\begin{example}\label{ex:heat_forecasting}[Forecasting for the heat equation] The same equation and data as described in Example \ref{ex:heat} are used.
We predict the evolution of the heat equation by first estimating $K_{n,m}^{\tau}$ using functional EDMD. We then estimate eigenvectors $\{\nu_i\}_{i=1, \dots,5}$ and eigenvalues $\{\lambda_i\}_{i=1, \dots,5}$ of $K_{n,m}^{\tau}$. Hence the eigenoperators $\{\mathcal{E}_i\}_{i=1,\dots,5}$ are estimated to be
\begin{align*}
\mathcal{E}_i(u) &= (\nu_i)_1(u) + (\nu_i)_2 \frac{\partial u}{\partial x} + (\nu_i)_3 \frac{\partial^2 u}{\partial x^2}  + (\nu_i)_4 \sin(\tfrac{\pi x}{5}) \int_0^{10} \sin(\tfrac{\pi y}{5})u \,\mathrm{d}y \\& \qquad + (\nu_i)_5 \sin(\tfrac{2 \pi x}{5}) \int_0^{10} \sin(\tfrac{2 \pi y}{5})u \,\mathrm{d}y,
\end{align*}
and the eigenmodes $\{\gamma_k\}_{k=1,\dots,5}$ are $\gamma_k = \qty[\begin{pmatrix}
        \nu_1 & \nu_2 & \nu_3 & \nu_4 & \nu_5 \end{pmatrix}^{-1}e_1]_k$.
Subsequently we plot
$\sum_{i=1}^5 \gamma_i \lambda_i^{r} \ts \mathcal{E}_i(u(\cdot,0))$ for $r=0,5,10,15$ and $20$ which correspond to predictions of the solution at times $t=0,0.1,0.2,0.3$ and $0.4$, since lag time is $\tau = 0.02$. The results are visualized in Figure~\ref{fig:heat_predictions}.
\end{example}

\subsection{System identification}
\label{subsec:system_ident}

In this subsection we use the Koopman superoperator for system identification, i.e., identifying the terms of the underlying governing equations, inspired by \cite{generalised_edmd}. The goal is to identify the coefficients $c_i \in \mathbb{R}$ that approximate the dynamics of \eqref{eqn:pde} best such that
\begin{equation}
\label{eqn:pde2}
    \frac{\partial u}{\partial t} \approx \sum_{i=1}^n c_i \ts \mathcal{W}_i(u),
\end{equation}
using the training data described in Section~\ref{subsec:data}.

Assume we have the basis operators $\{\mathcal{W}_i\}_{i=1}^n$ such that $\mathcal{W}_l(u)=u$ for some $1 \leq l \leq n$. We estimate the projected generator of the Koopman superoperator, introduced in Definition \ref{def:pf_generator}, by computing
\begin{equation}\label{eqn:generator}
    L^{\tau}_{n,m} = \frac{1}{\tau} \log(K_{n,m}^{\tau}).
\end{equation}
Then, estimates $\widehat{c}_i$ of the coefficients $c_i$ are given by the entries of the $l$th column of $L^{\tau}_{n,m}$, i.e., $\widehat{c}_i = (L^{\tau}_{n,m})_{il}$. To see why this is the case, the next theorem shows that the estimated coefficients (from infinitely many data) converge to the true coefficients as $\tau \rightarrow 0$.

\begin{theorem}
Let $\phi^{\tau}$ be the continuous flow generated by \eqref{eqn:pde} and let $\mathbb{W}_n$ be the subspace spanned by the basis operators $\{\mathcal{W}_i\}_{i=1}^n$ with $\mathcal{W}_l(u)=u$ for some $1 \leq l \leq n$. Additionally, assume that $\mathbb{W}_n$ contains the right-hand side of \eqref{eqn:pde} (i.e., $\mathcal{Z} \in \mathbb{W}_n$), that $\{\mathcal{W}_i\}_{i=1}^n$ are linearly independent, and that $u(\cdot,t)$ is twice differentiable in $t$.  Let $L^{\tau} = \frac{1}{\tau} \log(K_{n}^{\tau})$, where $K_{n}^{\tau}$ is the matrix defined in Lemma~\ref{lem:K_n}. We assume that $K_{n}^{\tau}$ is twice continuously differentiable with respect to $\tau$. Then
\begin{equation*}
    \lim_{\tau \rightarrow 0} L^{\tau}_{il} = c_i.
\end{equation*}
\end{theorem}
 
\begin{proof}
The proof of this theorem will be split into three main claims.

\noindent\textit{Claim 1.}  For sufficiently small $\tau$ it holds that $\boldsymbol{\mathscr{K}}_n^{\tau} \mathcal{W}_l(u) = u + \tau \sum_{i} c_i \mathcal{W}_i(u) + \mathcal{O}(\tau^2)$.

\noindent\textit{Proof of Claim 1.} There exists a superoperator $\boldsymbol{\mathscr{C}}^\tau \colon \mathbb{W}_n \rightarrow \mathbb{W}_n$  such that
\begin{equation*}
    \int \|\boldsymbol{\mathscr{C}}^\tau \mathcal{W}_l(u) - \mathcal{W}_l(\phi^\tau(u))\|_{\Hh} \,\mathrm{d}\mathbf{Q}(u) = \mathcal{O}(\tau^2).
\end{equation*}
More specifically, for $\boldsymbol{\mathscr{C}}^\tau = \mathcal{W}_l + \sum_{i} c_i \mathcal{W}_i$ the above statement holds due to the assumption that $u$ is twice continuously differentiable w.r.t.\ $ \tau $. Since $\boldsymbol{\mathscr{K}}_n^{\tau}$ minimizes $\int \|\boldsymbol{\mathscr{A}} \mathcal{W}_l(u) - \mathcal{W}_l(\phi^{\tau}(u))\|_{\Hh} \,\mathrm{d}\mathbf{Q}(u)$, over $\boldsymbol{\mathscr{A}} \colon \mathbb{W}_n \rightarrow \mathbb{W}_n$, it holds that $\int \|\boldsymbol{\mathscr{K}}_n^{\tau} \mathcal{W}_l(u) - \mathcal{W}_l(\phi^t(u))\|_{\Hh} \,\mathrm{d}\mathbf{Q}(u)= \mathcal{O}(\tau^2)$, hence proving the first claim.

\noindent\textit{Claim 2.} $\lim_{\tau \rightarrow 0} K_{n,m}^{\tau} = I$.

\noindent\textit{Proof of Claim 2.} Recall that $K_{n}^{\tau} = C_{uu}^{-1} C_{uv}$. It holds that $\phi^t(u) \rightarrow u$ as $t \rightarrow 0$ and hence $C_{uv} \rightarrow C_{uu}$ as $\tau \rightarrow 0$. This implies $K_{n}^{\tau} \rightarrow I$ as $\tau \rightarrow 0$.

\noindent\textit{Claim 3.} It holds that $\lim_{\tau \rightarrow 0} \frac{1}{\tau} (\log\big(K_{n}^{\tau}\big) - (K_{n}^{\tau}-I)) = 0$.

\noindent\textit{Proof of Claim 3.} Since Claim 2 holds and $K_{n}^{\tau}$ is differentiable, there exists a sufficiently small $\tau$ such that $\|K_{n}^{\tau} - I \|_{F}< 1$. The series expansion of the matrix logarithm (found in \cite[Theorem 2.7]{matrixlog}) is
\begin{equation*}
    \log(K_{n}^{\tau}) = -(I -K_{n}^{\tau}) - \frac{(I-K_{n}^{\tau})^2}{2} - \frac{(I-K_{n}^{\tau})^3}{3} - \cdots
\end{equation*}
and converges. The Taylor expansion of $K_{n}^{\tau}$ around $0$ is
\begin{equation*}
    K_{n}^{\tau} = I + \tau \left.\frac{d K_{n}^{\tau}}{d\tau}\right|_{\tau=0} + r_n(\tau) = I + \tau (K_{n}^{0})' + r_n(\tau),
\end{equation*}
where $r_n(\tau) = \frac{1}{2} \tau^2 \left.\frac{d^2 K_{n}^{\tau}}{d\tau^2}\right|_{\tau=c} = \frac{1}{2} \tau^2 (K_{n}^{c})''$ for some $c \in (0,\tau)$. Hence, $I - K_{n}^{\tau} = -\tau (K_{n}^{0})' -\frac{1}{2} \tau^2 (K_{n}^{c})''$ and since $K_{n}^{\tau}$ is by assumption twice continuously differentiable $(K_{n}^{0})'$ and $(K_{n}^{c})''$ are finite. Combining the above, we obtain
\begin{align*}
    \lim_{\tau \rightarrow 0}  \frac{1}{\tau} \qty(\log(K_{n}^{\tau})\!-\!(K_{n}^{\tau}\!-\!I))\!&= \lim_{\tau \rightarrow 0} \frac{1}{\tau} \qty( -\sum_{j=1}^{\infty} \frac{(I-K_{n}^{\tau})^j}{j} - (K_{n}^{\tau}-I))
    \\ &=\! \lim_{\tau \rightarrow 0} - \frac{(-\tau (K_{n}^{0})'\!-\!\frac{1}{2} \tau^2 (K_{n}^{c})'')^2}{2 \tau} \!- \!\frac{(- \tau (K_{n}^{0})' - \frac{1}{2}\tau^2 (K_{n}^{c})'')^3}{3\tau}
    \\& \qquad - \sum_{j=4}^{\infty} \frac{(-\tau (K_{n}^{0})' - \frac{1}{2} \tau^2 (K_{n}^{c})'')^j}{j \tau}
    \\ & = \lim_{\tau \rightarrow 0}\frac{\mathcal{O}(\tau^2)}{\tau}
     = 0.
\end{align*}
The second equality holds because $\|K_{n}^{\tau} - I\|< 1$, and we have  $\sum_{j=4}^{\infty} \frac{(I-K_{n}^{\tau} )^j}{j} < \infty$, which can be rewritten as
\begin{align*}
    \sum_{j=4}^{\infty} \frac{(-\tau (K_{n}^{0})' -\tau^2\frac{1}{2}(K_{n}^{c})'' )^j}{j}
    & =\sum_{j=4}^{\infty} \frac{\tau^j(-(K_{n}^{0})'-\tau\frac{1}{2}(K_{n}^{c})'' )^j}{j}
     \!=\!\tau^2 \qty(\sum_{j=4}^{\infty} \frac{\tau^{j-2}(-(K_{n}^{0})'-\tau \frac{1}{2}(K_{n}^{c})'')^j}{j}),
\end{align*}
with the term in the brackets being finite. Therefore, Claim 3 is proven.

Now recall the definition of $W^{(n)}$ in \eqref{eqn:Wn}. Consider
\begin{align*}
\lim_{\tau \rightarrow 0} \frac{((K_{n}^{\tau}-I)e_l)^{\top} W^{(n)}(u)}{\tau} &=
    \lim_{\tau \rightarrow 0} \frac{(K_{n}^{\tau} e_l)^{\top} W^{(n)}(u) - e_l^{\top} W^{(n)}(u) }{\tau}
    = \lim_{\tau \rightarrow 0} \frac{\boldsymbol{\mathscr{K}}_n^{\tau} \mathcal{W}_l(u) - \mathcal{W}_l(u)}{ t}
    \\ &= \lim_{\tau \rightarrow 0} \frac{u + \tau \sum_i c_i \mathcal{W}_i(u) - u + \mathcal{O}(\tau^2)}{\tau} \quad \text{ (using Claim 1)}
    \\& = \sum_i c_i \mathcal{W}_i(u).
\end{align*}
Using Claim 3, we have
\begin{equation*}
    \lim_{\tau \rightarrow 0} \frac{1}{\tau} \qty(\qty(\log(K_{n}^{\tau}) - (K_{n}^{\tau}-I))e_l) ^{\top} W^{(n)}(u) = 0.
\end{equation*}
Hence, we obtain
\begin{align*}
    \lim_{\tau \rightarrow 0} \frac{1}{\tau} \qty(\log(K_{n}^{\tau})e_l)^{\top} W^{(n)}(u) &= \lim_{\tau \rightarrow 0} \frac{1}{\tau}((K_{n}^{\tau}-I)e_l) ^{\top} W^{(n)}(u)
    \\&= \sum_i c_i \mathcal{W}_i(u)
    = c^{\top} W^{(n)}(u).
\end{align*}
Using the linear independence of $\{W_i\}_{i=1}^n$ we conclude that
\begin{equation*}
    \lim_{\tau \rightarrow 0} \frac{1}{\tau} (\log(K_{n}^{\tau})e_l) = \lim_{\tau \rightarrow 0} (L^\tau)_l = c,
\end{equation*}
where $(L^\tau)_l$ is the $l^{\text{th}}$ column of $L^\tau $.
\end{proof}

\begin{remark}
Alternatively, inspired by \cite{Bramburger2023}, the generator of the Koopman superoperator can be computed using finite difference approximations. Note that
\begin{equation*}
    \boldsymbol{\mathscr{L}} \circ W (u) = \lim_{t \rightarrow 0} \frac{\boldsymbol{\mathscr{K}}^{\tau}  W (u)- W (u)}{t} \approx \frac{W (\phi^{\tau}(u))- W (u)}{\tau}
\end{equation*}
for some small fixed lag time $\tau>0$. The matrix representation of the generator projected onto $\mathbb{W}_n$ is $\dot{L}$ and is calculated by
\begin{equation*}
    \dot{L} = \qty(\mathcal{G} (W_u, W_u))^{-1} \mathcal{G}( W_u, \dot{W_v}),
\end{equation*}
where
\begin{equation*}
    \dot{W_v} = \begin{pmatrix}
    \frac{\mathcal{W}_1 (v_1)- \mathcal{W}_1 (u_1)}{t} & \frac{\mathcal{W}_1 (v_2)- \mathcal{W}_1 (u_2)}{t}& \cdots & \frac{\mathcal{W}_1 (v_m)- \mathcal{W}_1 (u_m)}{t}\\
    \frac{\mathcal{W}_2 (v_1)- \mathcal{W}_2 (u_1)}{t} & \frac{\mathcal{W}_2 (v_2)- \mathcal{W}_2 (u_2)}{t}& \cdots & \frac{\mathcal{W}_2 (v_m)- \mathcal{W}_2 (u_m)}{t} \\
    \vdots & \vdots &\ddots & \vdots \\
    \frac{\mathcal{W}_n (v_1)- \mathcal{W}_n (u_1)}{t} & \frac{\mathcal{W}_n (v_2)- \mathcal{W}_n (u_2)}{t} & \cdots & \frac{\mathcal{W}_n (v_m)- \mathcal{W}_n (u_m)}{t}
    \end{pmatrix}
\end{equation*}
and $\dot{W_v}$ is an approximation of the matrix representation of the projected generator $L_{n,m}^{\tau}$. We would like to note, however, that using the logarithm to estimate the matrix representation of the generator yields better numerical results for larger lag times.
\end{remark}

\begin{example}[System identification for heat equation]
\label{ex:heat_sys_id}
    We apply functional EDMD to the same equation and data as described in Example \ref{ex:heat}. The matrix $K_{n,m}^{\tau}$ is estimated and the generator is computed as in \eqref{eqn:generator}. Lastly the first column of the computed generator contains the estimated coefficients. The results are shown in Figure~\ref{fig:heat_system_identification}. It is clear that the coefficients are estimated accurately as the only non-zero term of the PDE is $\frac{\partial^2 u}{\partial x^2}$ and the coefficient $D=2$ is identified correctly.

\end{example}

\section{Related methods}
\label{sec:alternative}

This section focuses on comparing our functional EDMD method with related algorithms. More explicitly, we show that some variants of DMD can be written as special cases of the novel functional EDMD algorithm introduced in this paper.

\subsection{EDMD}

EDMD can be regarded as a special case of functional EDMD. More specifically, consider the system
\begin{equation*}
    \dot{x} = f(x), \quad x(0)=x_0,
\end{equation*}
where $x \in \mathbb{R}^d$, $\dot{x}$ the time derivative of $x$, for some (possibly nonlinear) function $f \colon \mathbb{R}^d \rightarrow \mathbb{R}^d$. In this case, $\Hh= \mathbb{D} = \mathbb{R}^d$. The inner product on $\mathbb{R}^d$ is now defined as $\langle x,y \rangle_{\Hh} = x^\top y$. We can view EDMD as a special case of functional EDMD as follows: Recall that EDMD requires a library of functions $\{ \theta_i\}_{i=1}^n$, with $\theta_i \colon \mathbb{R}^d \rightarrow \mathbb{R}$. The input data is $\{(u_k,v_k)\}_{k=1}^m$, where $u_k=x(0)$ and $v_k=x(\tau)$ for $m$ a different initial conditions (or $u_k=x((k-1)\tau)$ and $v_k = x(k\tau)$; or a combination of the aforementioned schemes, as described in Subsection \ref{subsec:data}). The EDMD estimate of the Koopman operator is
\begin{equation*}
    K_{(\theta)}^{\tau} = (\Theta_{uu})^{-1} \Theta_{uv},
\end{equation*}
where
\begin{align*}
    \qty[\Theta_{uu}]_{ij} &= \frac{1}{m} \sum_{k=1}^n \theta_i(u_k) \theta_j(u_k), \quad
    \qty[\Theta_{uv}]_{ij} = \frac{1}{m} \sum_{k=1}^m \theta_i(u_k) \theta_j(v_k).
\end{align*}
The matrix $K_{n,m}^{\tau}$ of functional EDMD coincides with $K_{(\theta)}^{\tau}$ when the basis operators $\mathcal{W}_i \colon \mathbb{R}^d \rightarrow \mathbb{R}^d$ are defined to be
\begin{equation*}
    \mathcal{W}_i = \frac{1}{\sqrt{d}} \begin{pmatrix}
    \theta_i \\ \theta_i \\ \vdots \\ \theta_i
\end{pmatrix}.
\end{equation*}
This is clear since
\begin{align*}
    [\widehat{C}_{uu}]_{ij} &= \frac{1}{m}\sum_{k=1}^m \langle \mathcal{W}_i(u_k),\mathcal{W}_j(u_k) \rangle_{\Hh} = \frac{1}{m}\sum_{k=1}^m \mathcal{W}_i(u_k)^{\top} \mathcal{W}_j(u_k)  =\frac{1}{m}\sum_{k=1}^m  \frac{1}{d} \sum_{l=1}^d \theta_i(u_k) \theta_j(u_k) \\ &= \frac{1}{m}\sum_{k=1}^m \theta_i(u_k) \theta_j(u_k) = [\Theta_{uu}]_{ij} \\
    [\widehat{C}_{uv}]_{ij} &=\frac{1}{m} \sum_{k=1}^m \langle \mathcal{W}_i(u_k),\mathcal{W}_j(v_k) \rangle_{\Hh} =\frac{1}{m} \sum_{k=1}^m \mathcal{W}_i(u_k)^{\top}\mathcal{W}_j(v_k)   =\frac{1}{m}\sum_{k=1}^m  \frac{1}{d} \sum_{l=1}^d \theta_i(u_k) \theta_j(v_k)\\ & = \frac{1}{m}\sum_{k=1}^m \theta_i(u_k) \theta_j(v_k) =[\Theta_{uv}]_{ij}.
\end{align*}

\subsection{Functional DMD}

Another algorithm similar to functional EDMD is functional DMD \cite{fdmd}. Functional DMD is the extension of DMD to infinite-dimensional systems that estimates finite-rank operators from functional data such as observables, densities, or wavefunctions. The aim of the algorithm is to estimate eigenvalues and eigenfunctions of the underlying infinite-dimensional system, which can be used for detecting clusters, estimating invariant densities, finding metastable states and forecasting dynamics.

Let $\{(u_k,v_k)\}_{k=1}^m$ be the functional data input as described in Subsection \ref{subsec:data}. Let $C_{uu}^{(U)}, C_{uv}^{(U)} \in \mathbb{R}^{m \times m}$ be such that
\begin{equation*}
    [C_{uu}^{(U)}]_{ij} = \langle u_i, u_j \rangle_{\Hh}, \quad [C_{uv}^{(U)}]_{ij} = \langle u_i, v_j \rangle_{\Hh}.
\end{equation*}
Then the operator of the underlying system is
\begin{equation*}
    K_{(U)}^{\tau} = \qty(C_{uu}^{(U)})^{-1} C_{uv}^{(U)}.
\end{equation*}
If $\{(u_k,v_k)\}_{k=1}^m$ are all distinct from each other, then for an appropriate choice of basis operators, functional EDMD can be reduced to functional DMD. More precisely, if the basis operators are chosen to be $\{\mathcal{W}_i\}_{i=1}^m$, with
\begin{equation*}
    \mathcal{W}_i(u) =
    \begin{cases}
      u, & \text{ if } u=u_i \text{ or if } u=v_i, \\
      0, & \text{ otherwise},
    \end{cases}
\end{equation*}
then we have that
\begin{align*}
    \big[\widehat{C}_{uu}\big]_{ij}\!&= \frac{1}{m}\sum_{k=1}^m \langle \mathcal{W}_i(u_k),\mathcal{W}_j(u_k) \rangle_{\Hh} =\!\frac{1}{m}\langle u_i, u_j \rangle_{\Hh} = \frac{1}{m}\big[C_{uu}^{(U)}\big]_{ij},
    \\
    \big[\widehat{C}_{uv}\big]_{ij}\!&= \frac{1}{m}\sum_{k=1}^m \langle \mathcal{W}_i(u_k),\mathcal{W}_j(v_k) \rangle_{\Hh} =\!\frac{1}{m}\langle u_i, v_j \rangle_{\Hh} = \frac{1}{m}\big[C_{uv}^{(U)}\big]_{ij}.
\end{align*}
This algorithm is similar to functional EDMD in that both algorithms take as input functional data and output information about the global behavior of infinite-dimensional systems. Their main difference is that functional EDMD makes use of basis operators and finds eigenoperators, whilst functional DMD estimates eigenfunctions.

\subsection{Generalized EDMD}

The generalized EDMD algorithm described in \cite{generalised_edmd} (a special case was also proposed in \cite{distributional_koopman}) is a data-driven method that determines a finite-dimensional approximation of the Koopman semigroup and computes the approximate spectral properties of the Koopman operator associated with the infinite-dimensional system.

As described in Subsection \ref{subsec:data}, we have $m$ data pairs $\{(u_k,v_k)\}_{k=1}^m$ with lag time $\tau$, i.e., $v_k = \phi^{\tau}(u_k)$. Suppose we have $n$ basis functionals $\{\zeta_i\}_{i=1}^n$, where each functional is $\zeta_i \colon \mathbb{D} \rightarrow \mathbb{C}$, $\zeta_i \in \mathbb{F}$ (it is assumed that $\zeta_i$ are bounded continuous functionals). Let  $\mathbb{F}_n:= \mspan\{ \zeta_1, \zeta_2, \dots,\zeta_n \}$ be the linear subspace spanned by the basis functionals. Firstly, we evaluate $\zeta_i(u_k)$ and $\zeta_i(v_k)$ for all $ i=1,2,\dots,n $ and $k=1,\dots,m$ and construct the matrices
\begin{align*}
    Z_u &= \begin{pmatrix}
        \zeta_1(u_1) & \zeta_2(u_1) & \cdots & \zeta_n(u_1) \\
        \zeta_1(u_2) & \zeta_2(u_2) & \cdots & \zeta_n(u_2)\\
         &  & \ddots & \\
        \zeta_1(u_m) & \zeta_2(u_m) & \cdots & \zeta_n(u_m)
        \end{pmatrix}, \quad
     Z_v = \begin{pmatrix}
        \zeta_1(v_1) & \zeta_2(v_1) & \cdots & \zeta_n(v_1) \\
        \zeta_1(v_2) & \zeta_2(v_2) & \cdots & \zeta_n(v_2)\\
         &  & \ddots & \\
        \zeta_1(v_m) & \zeta_2(v_m) & \cdots & \zeta_n(v_m)
    \end{pmatrix}.
\end{align*}
Provided that $m \geq n$, we approximate the matrix representation of the projected Koopman operator as
\begin{equation*}
    K_{(\mathbb{F}_n)}^{\tau} = Z_u^{\dagger} Z_v,
\end{equation*}
where $Z_u^{\dagger}$ is the Moore--Penrose pseudoinverse of $Z_u$. Then, the eigenvalues and eigenvectors of $K_{(\mathbb{F}_n)}^{\tau}$ are computed. The eigenvectors determine what linear combination of the basis functionals construct eigenfunctionals.

The matrix representation of the projected generator is estimated as
\begin{equation*}
    L_{(\mathbb{F}_n)}^{\tau} = \frac{1}{\tau} \log(Z_u^{\dagger} Z_v).
\end{equation*}
It is possible to perform system identification using generalized EDMD. Suppose the choice of basis functionals is $\zeta_i(u)= \langle \mathcal{W}_i(u),w \rangle_{\mathbb{X}}$, where the inner product here is taken to be integration of their product over the space $\mathbb{X}$, $w$ is some weighting function and $\mathcal{W}_i$ basis operators such that $\mathcal{Z}(u) = \sum_{i=1}^n c_i \mathcal{W}_i$ for some $c_i \in \mathbb{R}$, i.e., the underlying PDE is as described in \eqref{eqn:pde2}. It is assumed that $\mathcal{W}_i$, $\mathbb{X}$ and $w$ are such that $\zeta_i$ are bounded continuous functionals.
Let $\zeta_1$ be such that $\zeta_1(u) = \langle \mathcal{W}_1(u), w \rangle_{\mathbb{X}}$, where $\mathcal{W}_1(u)=u$. Then, the first column of $L_{(\mathbb{F}_n)}^{\tau}$ contains the estimates of the coefficients $c_i$. For more details, see \cite{generalised_edmd}. Note that the choice of $w$ makes this procedure difficult to work with, as there is no straightforward way for choosing appropriate $w$. Additionally, if the basis functionals are linearly dependent, many choices of $w$ need to be made.

As seen in Table~\ref{tab:comparison} in Section \ref{sec:numerical results} the system identification results using functional EDMD are generally better than the results using generalized EDMD. We conjecture that this is due to the fact that the functionals $\zeta$ reduce all the information of their input $u$ to a scalar value, whereas the basis operators used for functional EDMD retain more information of $u$ as they map objects from $\Hh$ to $\Hh$. Thus, functional EDMD keeps more information of the input than generalized EDMD.

We remark that generalized EDMD can be viewed as a special case of the functional EDMD algorithm (assuming that $\int_{\mathbb{X}} 1\,\mathrm{d}x < \infty$). Recall that the Koopman operator is estimated as
\begin{equation*}
    K_{(\mathbb{F}_n)}^{\tau} = Z_u^{\dagger} Z_v =(Z_u^{\top} Z_u)^{-1} Z_u^{\top} Z_v.
\end{equation*}
Let the matrices $Z_{uu}$ and $Z_{uv}$ be $Z_{uu}= Z_u^{\top} Z_u$ and $Z_{uv}= Z_u^{\top} Z_v$.
Observe that
\begin{equation*}
\begin{aligned}
    [Z_{uu}]_{ij} &= \sum_k^m \zeta_i(u_k) \zeta_j(u_k), \quad [Z_{uv}]_{ij} = \sum_k^m \zeta_i(u_k) \zeta_j(v_k).
    \end{aligned}
\end{equation*}
For the choice of inner product
\begin{equation*}
    \langle  f,g \rangle_{\Hh} = \frac{\int_{\mathbb{X}} f(x) g(x) \,\mathrm{d}x }{\int_{\mathbb{X}} 1 \,\mathrm{d}x}
\end{equation*}
and the eigenoperators
\begin{equation*}
    \mathcal{W}_i(u)(x) = \zeta_i(u), \quad \forall x \in \mathbb{X},
\end{equation*}
we obtain that
\begin{align*}
    [\widehat{C}_{uu}]_{ij} &= \frac{1}{m} \sum_{k=1}^m \langle \mathcal{W}_i(u_k), \mathcal{W}_j(u_k) \rangle_{\Hh} =\frac{1}{m} \sum_{k=1}^m \frac{\int_{\mathbb{X}} \zeta_i(u_k) \zeta_j(u_k) \,\mathrm{d}x }{\int_{\mathbb{X}} 1 \,\mathrm{d}x}
    = \frac{1}{m}\sum_{k=1}^m \zeta_i(u_k) \zeta_j(u_k) = \frac{1}{m}[Z_{uu}]_{ij},\\
    [\widehat{C}_{uv}]_{ij} &=\frac{1}{m} \sum_{k=1}^m \langle \mathcal{W}_i(u_k), \mathcal{W}_j(v_k) \rangle_{\Hh } =\frac{1}{m} \sum_{k=1}^m \frac{\int_{\mathbb{X}} \zeta_i(u_k) \zeta_j(v_k) \,\mathrm{d}x }{\int_{\mathbb{X}} 1 \,\mathrm{d}x}
    = \frac{1}{m}\sum_{k=1}^m \zeta_i(u_k) \zeta_j(v_k) =\frac{1}{m} [Z_{uv}]_{ij}.
\end{align*}
Therefore, it holds that
\begin{equation*}
\begin{aligned}
    K_{n,m}^{\tau} &=\qty(\frac{1}{m}\mathcal{G}( W_u, W_u))^{-1} \frac{1}{m}\mathcal{G}(W_u, W_v) =\qty(\frac{1}{m}Z_{uu})^{-1}\frac{1}{m}Z_{uv} = K_{(\mathbb{F}_n)}^{\tau}.
    \end{aligned}
\end{equation*}

\subsection{PDE-FIND}

The PDE-FIND algorithm was proposed in \cite{pdefind}. It aims to perform system identification of PDEs. A choice of basis for the possible terms of the right-hand side of the PDE needs to be made, similarly to how $\{\mathcal{W}_i\}$ need to be chosen for functional EDMD. The main difference between system identification via PDE-FIND and functional EDMD is that the former requires access to the time derivatives of the PDE, whereas functional EDMD circumvents the need of time derivatives by leveraging matrix logarithms. Moreover, PDE-FIND uses ridge-regression, whilst functional EDMD uses standard least-squares. More precisely, PDE-FIND solves the minimization problem
\begin{equation*}
    \widehat{\xi} = \argmin_{\xi \in \mathbb{C}^d} \| \Omega \xi - U_t  \|_2^2 + \delta \| \xi \|_2^2,
\end{equation*}
where $\delta \in \mathbb{R}^{+}$, $\Omega \in \mathbb{C}^{mq \times n}$, $\widehat{\xi} \in \mathbb{C}^d$, and $U_t \in \mathbb{C}^{mq}$. We note that $\widehat{\xi}$ contains the estimates of the coefficients of the terms of the PDE (we can think of the candidate terms of the PDE as basis operators $\{\mathcal{W}_i\}_{i=1,2,\dots n}$). The parameters have the following interpretation: $m$ is the number of time points, $q$ the number of spatial locations, and $n$ the number of candidate terms of the PDE. The input to this algorithm is the solution of the PDE $u$ in the form of $\big\{(u_k, \frac{\partial u_k}{\partial t})\big\}_{k=1}^m$, where $u_k(\cdot)=u(t_k,\cdot)$ evaluated at $q$ spatial points, $\frac{\partial u_k}{\partial t} = \frac{\partial u}{\partial t}|_{t=t_k}$. The matrix $\Omega$ has as columns the candidate terms of the PDE evaluated at all $\{u_k\}$. More specifically, $\Omega_{1:q,j} = \mathcal{W}_j(u_1)(x_q)$, where $x_q$ is a vector containing the $q$ spatial points. Similarly, $\Omega_{q:2q-1,j} = \mathcal{W}_j(u_2)(x_q)$, $\Omega_{2q:3q-1,j} = \mathcal{W}_j(u_3)(x_q)$ and so on. Hence, $\Omega$ is reminiscent of a discretized version of $W_u$ defined in \eqref{eqn:X_Y_matrices} for the functional EDMD formulation. The vector $U_t$ contains all the time derivatives of the solution $u$.

While PDE-FIND focuses solely on system identification, functional EDMD allows us to compute eigenoperators and to directly forecast the dynamics. Instead of finding only the vector $\xi$, functional EDMD attempts to find a matrix. Therefore, more information is learned from the data using functional EDMD, which results in better approximations of the underlying system (this can be seen in Table~\ref{tab:comparison} in Section \ref{sec:numerical results}). Requiring time derivatives of the input solution is another limitation of PDE-FIND, whilst it is not an issue for functional EDMD.

\section{Numerical results}
\label{sec:numerical results}

We now demonstrate the efficiency and accuracy of the functional EDMD algorithm and show how it can be used for estimating eigenoperators, forecasting, and system identification. In this section, our data is noisy, due to simulation errors, as well as due to the propagation of chaos \cite{chen2024IMA}. We would like to note that when applying this methodology to noisy data, the spectrum of the finite dimensional approximation is not necessarily a good approximation of the spectrum that would be obtained with noise-free data \cite{edmd}.

\subsection{Riccati equation}
In this subsection we consider a Riccati-type equation, inspired by \cite[Section M11]{riccati},
\begin{equation} \label{eqn:riccati}
    \frac{\partial u}{\partial t} = a \ts u + b \ts u^2,
\end{equation}
with parameters $a, b \ne 0$. If the initial condition of the equation is $u(x,0)$, then the solution at time $t$ is
\begin{equation*}
    u(x,t) = \frac{a e^{a t} u(x,0)}{a - bu(x, 0)(e^{a t} - 1)}.
\end{equation*}
It follows that $\mathcal{E}(u)= \frac{u}{a + b \ts u}$ is an eigenoperator corresponding to the eigenvalue $e^{at}$ since
\begin{align*}
    \mathcal{E}(u(x,t)) &= \frac{u(x,t)}{a + b \ts u(x,t)}
    \\&= \frac{a \ts e^{at} u(x,0)}{a - b \ts u(x,0)(e^{a t} - 1)}  \cdot \frac{a\!-\!b \ts u(x,0)(e^{a \ts t}\!-\!1)}{a(a - b \ts u(x,0)(e^{a t}\!-\!1))\!+\!b \ts a \ts e^{a t} u(x,0)}
    \\& = \frac{a \ts e^{at} u(x,0)}{a(a\!-\!b \ts u(x,0)(e^{a t}\!-\!1))\!+\!b \ts a \ts e^{a t} u(x,0)}
     = \frac{e^{a t} u(x,0)}{a + b \ts u(x,0)}
\end{align*}
so that
\begin{align*}
    \boldsymbol{\mathscr{K}}^{t}  \mathcal{E}(u(x,0)) &= \mathcal{E}(u(x,t))
    = e^{at} \frac{ u(x,0)}{a+ bu(x,0)}
    = e^{at}  \mathcal{E}(u(x,0)).
\end{align*}
Note that if $\left| \frac{b \ts u(x, \cdot)}{a} \right| <1$ for all $x$, $\mathcal{E}$ can be expanded as
\begin{equation}
\label{eqn:riccati_eigen}
    \mathcal{E}(u) = \frac{u}{a} - \frac{bu^2}{a^2} + \frac{b^2 u^3}{a^3} - \frac{b^3 u^4}{a^4} + \cdots.
\end{equation}
Thus, the basis operators $ \mathcal{W}_k(u) = u^k $, with $k=1,2,\dots$ can be used to estimate $\mathcal{E}$.

For the numerical simulation, we choose the parameters $a = 2$ and $b = 1$, the domain $\mathbb{X} = [0,2 \pi]$, and the initial condition $u_0(x)= \frac{1}{5}\cos(cx+d)$. We generate $30$ solutions of the equation, each with different parameters $c$ and $d$, where $c$ and $d$ are uniformly sampled from the intervals $(1,3)$ and $(0,3)$, respectively. Each solution from $t=0$ to $t=0.8$ is computed using the forward Euler method with time step $\Delta t = 0.01$ and $100$ spatial grid points. We choose the lag time $\tau=0.1$ and the basis operators
\begin{align*}
    \mathcal{W}_1(u)&=1, & \mathcal{W}_2(u) &= u, & \mathcal{W}_3(u) &= u^2, \\ \mathcal{W}_4(u) &= u^3, & 
     \mathcal{W}_5(u) &= u^4, & \mathcal{W}_6(u) &= u^5, \\ && \mathcal{W}_7(u) &=u^6, &&
\end{align*}
where $1$ is the constant function. The motivation for this choice of basis operators is so that the eigenoperator found in \eqref{eqn:riccati_eigen} can be approximated by a linear combination of these operators. The input data to functional EDMD are thus 240 pairs $\{ (u_k, v_k) \}$ of numerical solutions. More specifically, the input data contains $30$ numerical solutions, each numerical solution provides 8 pairs of $\{ (u_k, v_k)\}$ with $v_k$ being equal to a time-lagged $u_k$ after time $\tau=0.1$.

\begin{figure*}[t]
    \centering
    \begin{subfigure}[c]{0.48\textwidth}
        \centering
        \includegraphics[width=\linewidth]{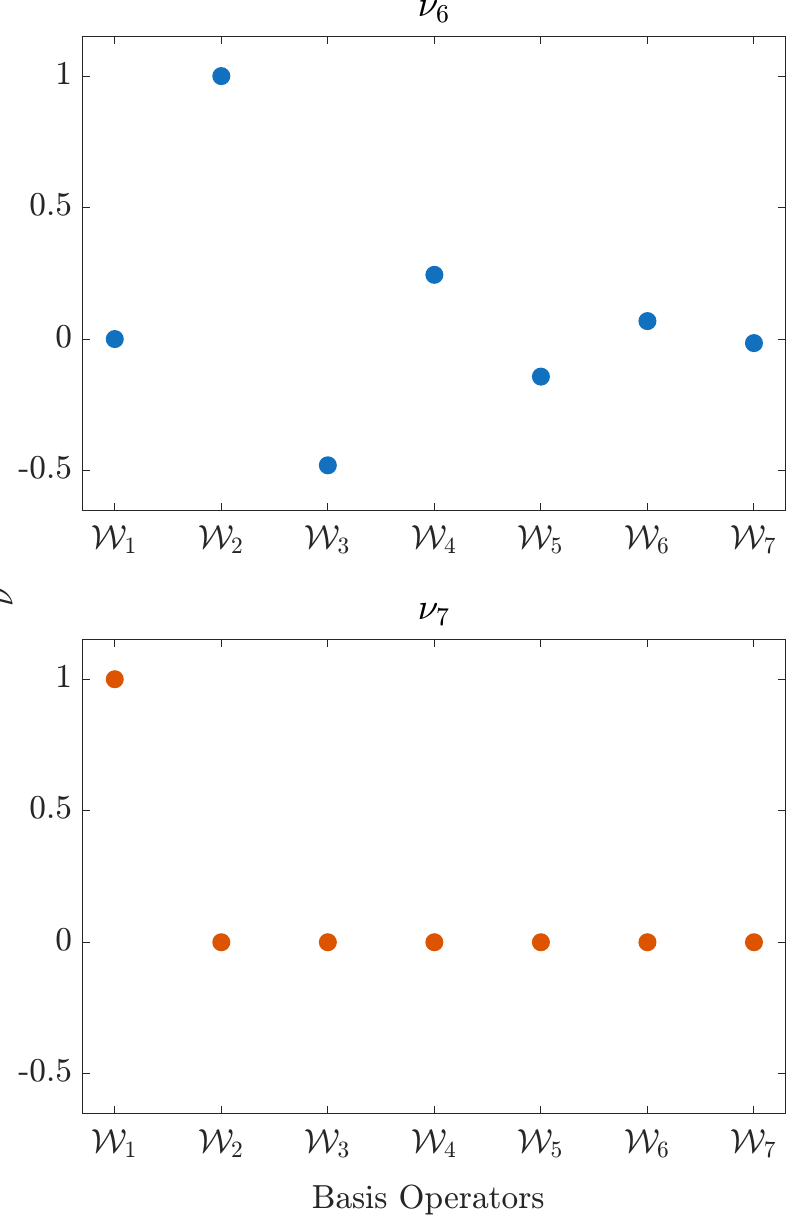}
        \caption{Eigenoperators}
        \label{fig:riccati_eigenoperators}
    \end{subfigure}
    \hfill
    \begin{minipage}[c]{0.48\textwidth}
        \centering
        \begin{subfigure}[t]{\linewidth}
            \centering
            \includegraphics[width=0.87\linewidth]{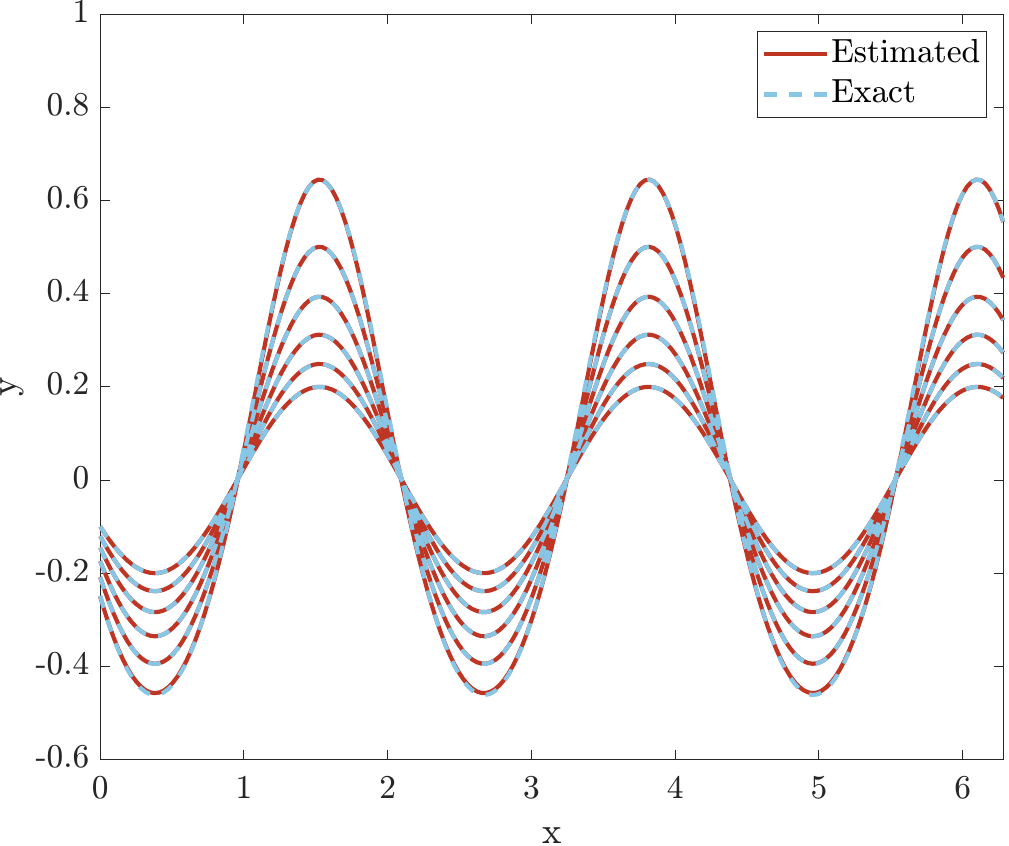}
            \caption{Predictions}
            \label{fig:riccati_predictions}
        \end{subfigure}
        \hspace*{0.08cm}
        \begin{subfigure}{\linewidth}
            \centering
            \includegraphics[width=\linewidth]{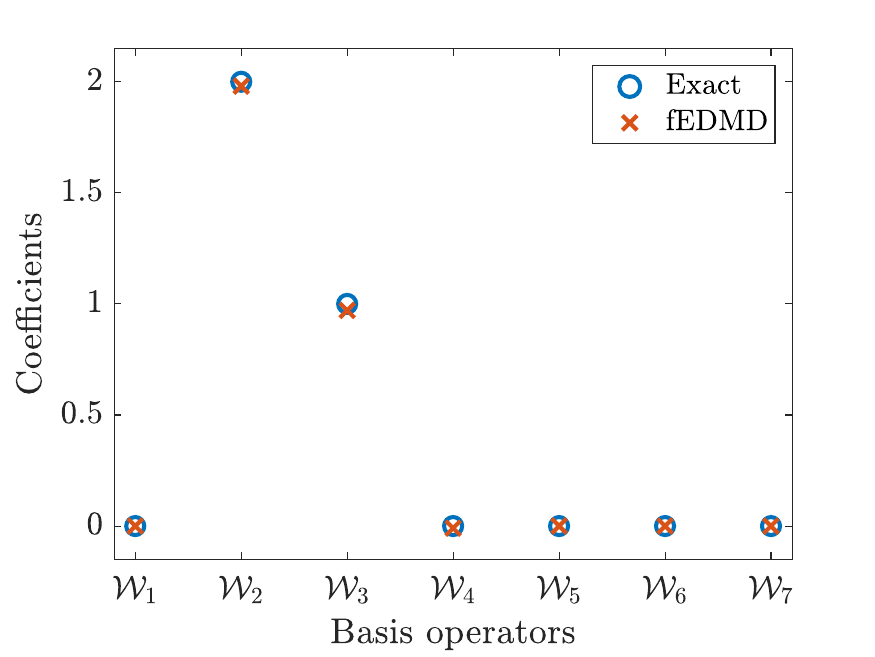}
            \caption{System identification}
            \label{fig:riccati_system_identification}
        \end{subfigure}
    \end{minipage}

    \caption{Analysis of the Riccati equation. The first plot (a) shows the sixth and seventh eigenoperators of the Riccati equation. The $x$-axis represents $\mathcal{W}_j$ the $y$-axis corresponds to the coefficient $(\nu_i)_j$ for each  eigenoperator $\mathcal{E}_i$. Plot (b) presents the predicted and exact solutions of the Riccati equation at times $t=0$, $t=0.1$, $\dots$,  $t=0.5$. The former is depicted using solid red lines and the latter using dashed blue lines. Lastly, plot (c) illustrates the coefficients of terms of the Riccati equation.}
    \label{fig:riccati}
\end{figure*}

We compute the Koopman superoperator, its eigenvalues and eigenvectors. Two of the eigenoperators $ \mathcal{E}_i = \sum_{j=1}^7 (\nu_i)_j \mathcal{W}_j$ (for $i=6$ and $i=7$) are visualized in Figure~\ref{fig:riccati_eigenoperators}. The approximated eigenvalues are  $\widehat{\lambda}_6 \approx 1.22$, and $\widehat{\lambda}_7 = 1$. In particular, we have
\begin{equation*}
    \mathcal{E}_6 \approx u -0.48 u^2 + 0.24 u^3 - 0.14 u^4 + 0.068 u^5 - \cdots,
\end{equation*}
which approximates the eigenoperator $\mathcal{E}$ with $a=2$ and $b=1$ described in \eqref{eqn:riccati_eigen} (scaled by a factor of $2$)
\begin{equation*}
    \mathcal{E} = \frac{u}{2} - \frac{u^2}{4} + \frac{u^3}{8} - \frac{u^4}{16} + \frac{u^5}{32} - \cdots.
\end{equation*}
This illustrates that we have estimated one of the eigenoperators of the system accurately. The analytical eigenvalue corresponding to this eigenoperator is $e^{a \tau} = e^{0.2} \approx 1.22$ which is approximately the same as the value of $\widehat{\lambda}_6$. Additionally the eigenoperator $ \mathcal{E}_7 = 1$ can be easily verified to be an eigenoperator (as it sends all solutions to the constant function $1$) and both its exact and numerically estimated eigenvalue $\widehat{\lambda}_7$ are 1.

We then predict the dynamics of the Riccati equation as shown in Figure~\ref{fig:riccati_predictions}. We observe that the prediction is very accurate.

Lastly, we compute the generator of the Koopman superoperator and the estimated coefficients $\widehat{c}_i$. Note that the right-hand side can be written as a linear combination of the basis operators. The estimated $\widehat{c}_i$ and exact $c_i$ coefficients are illustrated in Figure \ref{fig:riccati_system_identification}. 

\subsection{Interacting particle system with cubic interaction kernel}
\label{subsec:cubic}

In many real-world situations, complete particles' trajectories may not be available. For example, in the cases of dense crowd dynamics \cite{dense_crowd}, collective cell migration \cite{cell_migration}, and fish school motion~\cite{fish_schools}, labeling and tracking particles individually might not be feasible. In such cases, distributions of ensembles at different time instances are the only accessible data. Hence, we use the aforementioned functional EDMD algorithm to infer the dynamics, with distributional snapshots (empirical densities) of observables as input data.

We consider the interacting particle system
\begin{align} \label{eqn:IPS}
    d X_t^i\! &=\!\sin\!\big(X_t^i\big) \ts \mathrm{d}t\!-\!\tfrac{\kappa}{M}\!\sum_{j=1}^M\!\big(X_t^i - X_t^j\big)^3 \, \mathrm{d}t\!+\!\sqrt{\tfrac{2}{\beta}} \ts \mathrm{d} W_t^i, \\
    X_0^i &\sim \mathcal{N}(\mu, \sigma^2), \quad i=1,2,\dots,M. \nonumber
\end{align}
The density of the particles satisfies the McKean--Vlasov PDE (for more details see \cite{mean_field_pde})
\begin{equation*}
\begin{aligned}
    \frac{\partial u}{\partial t} &= \frac{1}{\beta} \frac{\partial^2 u}{\partial x^2}  - \frac{\partial}{\partial x} \big(u(x,t) \sin(x)\big) \\& \qquad+  \kappa \frac{\partial}{\partial x} \qty(  u(x,t) \int (x-y)^3 u(y,t) \,\mathrm{d}y),
    \end{aligned}
\end{equation*}
where $u(\cdot, 0)$ is a Gaussian function, $\kappa, \beta >0 $ and $x \in \mathbb{X} = \mathbb{R}$. 

\begin{figure}
    \centering
    \includegraphics[width=0.65\linewidth]{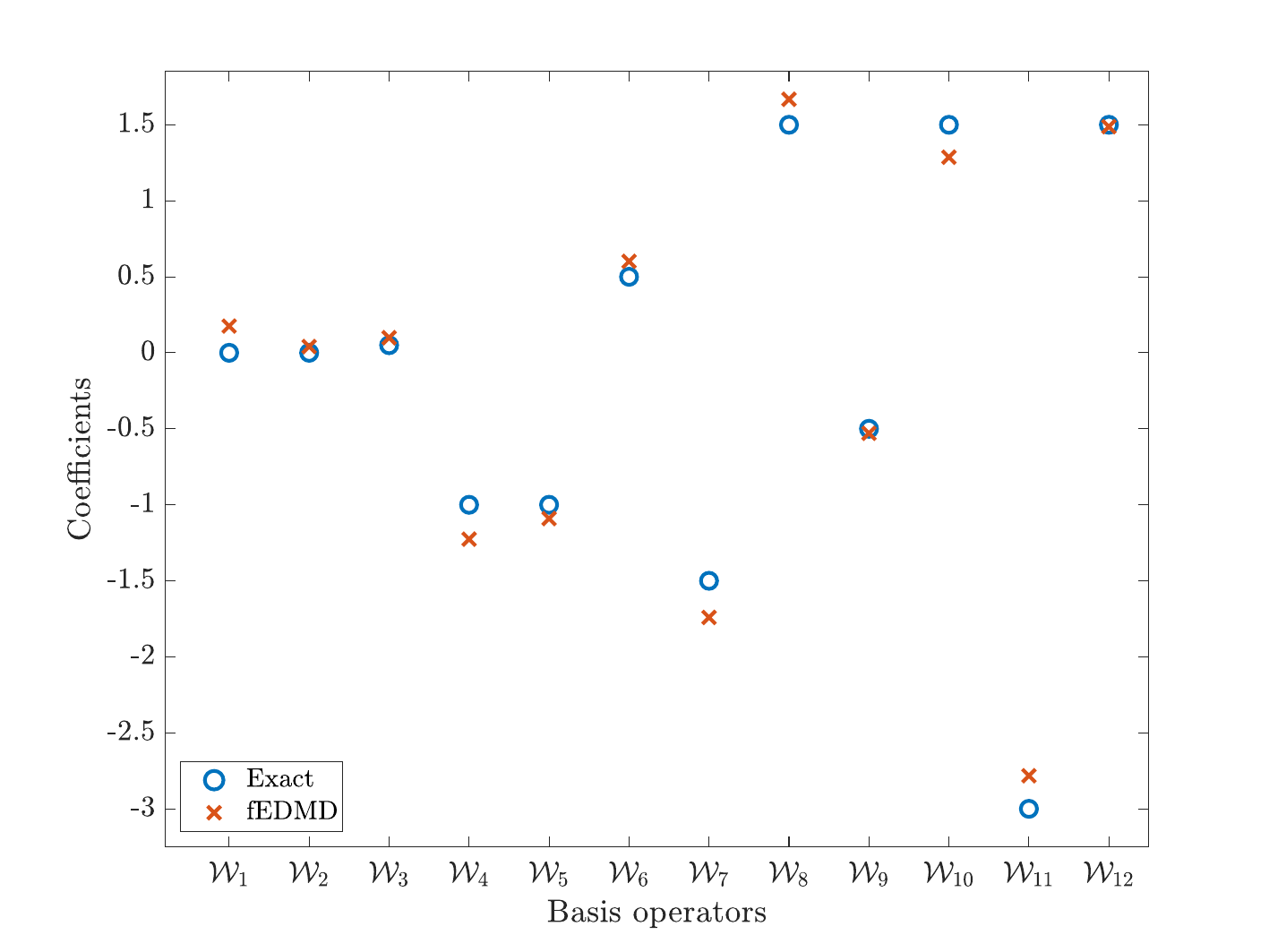}
    \caption{Estimated coefficients of terms contained in the McKean--Vlasov equation associated with the cubic interaction model. The $x$-axis represents $\mathcal{W}_i$ and the $y$-axis corresponds to the coefficient $c_i$. The blue dots are the exact coefficients and the orange crosses the estimated coefficients.}
    \label{fig:cubic_system_identification}
\end{figure}

The input is four empirical distribution evolutions (i.e., histograms) of $20000$ particles each, with different initial conditions $\mu \sim \operatorname{Unif}(-1,1)$ and $\sigma \sim \operatorname{Unif}(0.1,0.5)$, using $300$ grid points. The data input here is (smoothed\footnote{We smooth the densities obtained from histograms and the spatial derivatives of the densities using a triangular window smoothing, also called Bartlett window \cite{window}.}) empirical distributions of the particles at consecutive times with lag time $\tau=0.1$. Each simulation is run until $t=9.8$ is reached, which produces $98$ data pairs from each simulation, therefore the input contains $392$ data pairs in total. We choose the basis operators
\begin{align*}
    \mathcal{W}_1(u)&= u, &
    \mathcal{W}_2(u) &= \frac{\partial u}{\partial x},&
    \mathcal{W}_3(u) &= \frac{\partial^2 u}{\partial x^2}, \\
    \mathcal{W}_4(u) &= \frac{\partial u}{\partial x} \sin(x),&
    \mathcal{W}_5(u) &= \frac{\partial u}{\partial x} \cos(x),&
    \mathcal{W}_6(u) &= x^3 \frac{\partial u}{\partial x}, \\ 
    \mathcal{W}_7(u) &= x^2 \frac{\partial u}{\partial x} \int_{} y \ts u(y, \cdot) \, \mathrm{d}y, &
     \mathcal{W}_8(u) &= x \frac{\partial u}{\partial x} \int_{} y^2 u(y, \cdot) \, \mathrm{d}y,  &
     \mathcal{W}_9(u) &= \frac{\partial u}{\partial x} \int_{} y^3 u(y, \cdot) \, \mathrm{d}y, \\
    \mathcal{W}_{10}(u) &= x^2 u, 
     & \mathcal{W}_{11}(u) &= x \ts u \int_{} y \ts u(y,\cdot) \, \mathrm{d}y, 
    & \mathcal{W}_{12}(u) &= u  \int_{} y^2 u(y, \cdot) \, \mathrm{d}y.
\end{align*}
Due to \cite[Proposition 2.5]{chen2024IMA} the empirical distribution is close to the theoretical solution of the PDE. The system identification results can be found in Figure~\ref{fig:cubic_system_identification}. The example shows that it is possible to infer the potential and the interacting kernel from experimental noisy data using functional EDMD.

\subsection{Kuramoto--Sivashinsky equation}

\begin{figure}
    \centering
    \includegraphics[width=0.65\linewidth]{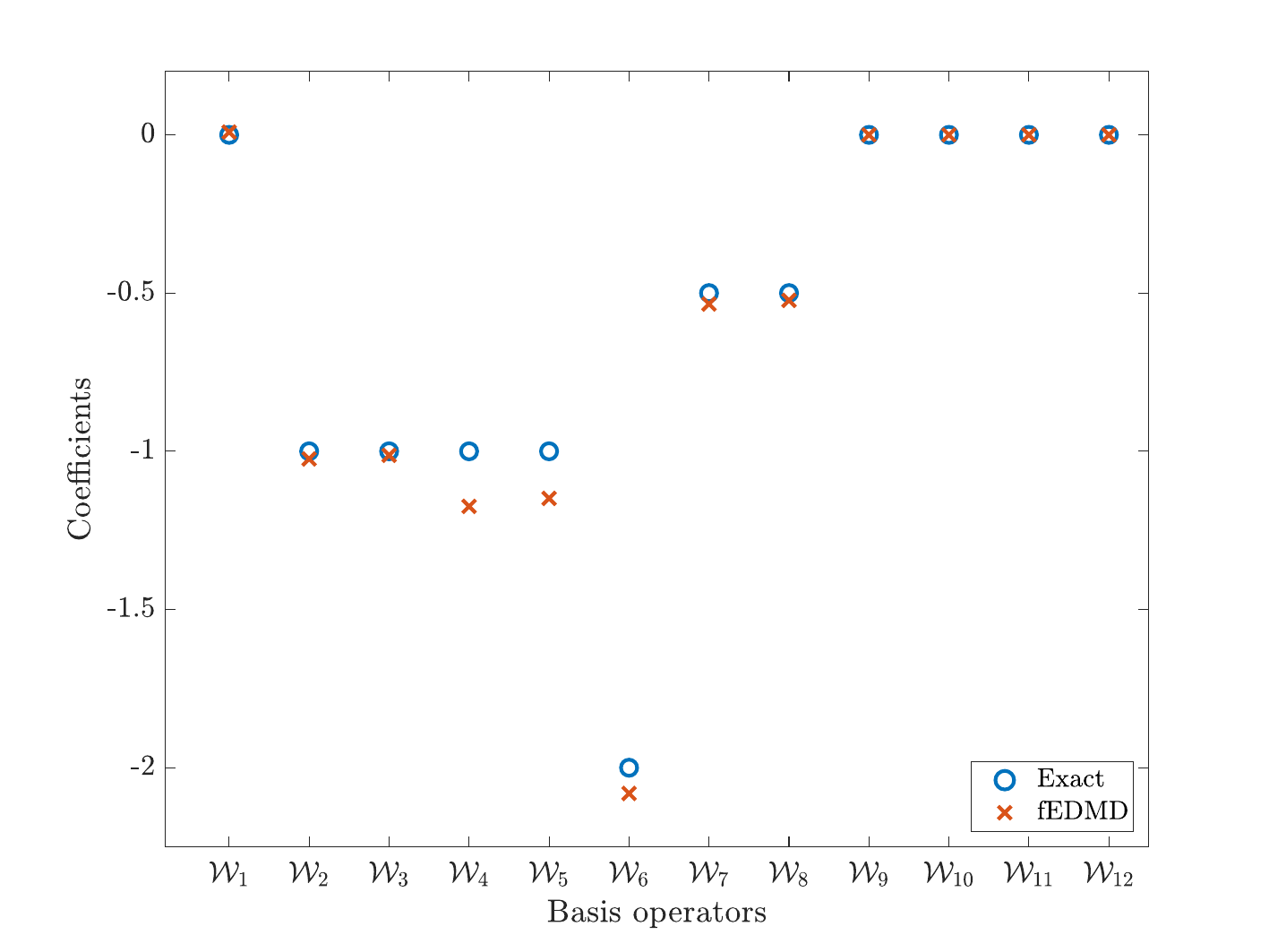}
    \caption{Estimated coefficients of terms contained in the Kuramoto--Sivashinsky equation. The $x$-axis represents $\mathcal{W}_i$ and the $y$-axis corresponds to the coefficient $c_i$. The blue dots are the exact coefficients and the orange crosses the estimated coefficients.}
    \label{fig:KS_system_identification}
\end{figure}

As a final example, we consider the two-dimensional Kuramoto--Sivashinsky equation, defined by
\begin{align*}
    \frac{\partial u}{\partial t} &= -\Delta u - \Delta^2 u - 0.5\abs{\nabla u}^2 \\
        &= -\frac{\partial^2u}{\partial x^2} -\frac{\partial^2u}{\partial y^2} -\frac{\partial^4u}{\partial x^4} -\frac{\partial^4u}{\partial y^4} -2 \frac{\partial^4u}{\partial x^2 \partial y^2}  - 0.5\qty(\frac{\partial u}{\partial x})^2 - 0.5\qty(\frac{\partial u}{\partial y})^2,
\end{align*}
with periodic boundary conditions and domain $\mathbb{X} = [0, 30\pi] \times [0, 30 \pi]$. We collect $149$ data pairs with lag time $\tau=0.2$ so that $u_1 = u(\ts\cdot\ts,0)$, $ v_1=u(\ts\cdot\ts,0.2)$ and so on until time $t=30$ is reached. The initial condition is $u_0(x,y) = \sin(\frac{4}{15}x)\sin(\frac{2}{15}y)$. We generate solutions using Shenfun \cite{Shenfun1, Shenfun2} with $128 \times 128$ grid points, choose the basis operators
\begin{align*}
    \mathcal{W}_1(u)&=u,
    & \mathcal{W}_2(u) &= \frac{\partial^2 u}{\partial x^2},
    & \mathcal{W}_3(u) &= \frac{\partial^2 u}{\partial y^2}, \\
    \mathcal{W}_4(u) &= \frac{\partial^4 u}{\partial x^4}, & \mathcal{W}_5(u) &= \frac{\partial^4 u}{\partial y^4}, &
     \mathcal{W}_6(u) &= \frac{\partial^4 u}{\partial x^2 \partial y^2}, \\  \mathcal{W}_7(u) &= \qty(\frac{\partial u}{\partial x})^2,
    & \mathcal{W}_8(u) &= \qty(\frac{\partial u}{\partial y})^2, &
    \mathcal{W}_9(u) &=\frac{\partial^2 u}{\partial x \partial y}, \\ \mathcal{W}_{10}(u) &= \frac{\partial^3 u}{\partial x^3},
    & \mathcal{W}_{11}(u) &= \frac{\partial^3 u}{\partial y^3},
    & \mathcal{W}_{12}(u) &= u^3,
\end{align*}
and apply functional EDMD in order to perform system identification. The results are shown in Figure \ref{fig:KS_system_identification}. We observe that, except for minor discrepancies, the coefficients are estimated accurately.
 
\subsection{Comparison}

We now compare the system identification capabilities of functional EDMD, PDE-FIND \cite{pdefind}, and generalized EDMD \cite{generalised_edmd}. We generate $N_{sim}$ simulations for each benchmark model. For each model and each method, we estimate the mean squared error
\begin{equation*}
    MSE = \frac{1}{N_{sim}}\sum_{j=1}^{N_{sim}} \| c- \widehat{c} \|^2_2,
\end{equation*}
where $c$ contains the exact coefficients and $\widehat{c}$ the estimated coefficients, and compute the standard deviation. Details regarding the numerical experiments can be found in Appendix~\ref{app:comparison_section}. The results are summarized in Table~\ref{tab:comparison}. It is evident that functional EDMD outperforms the other two approaches in terms of accuracy.
 
\begin{table}
    \centering
    \caption{Comparison of numerical errors incurred by functional EDMD, PDE-FIND, and generalized EDMD for six benchmark problems.}
    \label{tab:comparison}
\begin{tabular}{
|p{4cm}||p{3.4cm}|p{3cm}|p{3.4cm}|  }
 \hline
 \multicolumn{4}{|c|}{System identification errors ($MSE_{\text{std. dev.}}$)} \\
 \hline
 Model & Functional EDMD & PDE-FIND & Generalized EDMD\\
 \hline
KdV   & $0.0050_{0.0013}$    & $0.2683_{ 0.3925}$ &   $0.7228_{2.2760}$ \\
OU & $0.00007_{0.00003}$    &$0.0756_{0.0196}$  & $0.6412_{0.9815} $  \\
Burgers' equation & $0.6178_{1.7570}$    & $5.0900_{10.4985}$ &   $2.0370_{2.5709}$\\
Heat equation    & $0.000013_{0.000011}$ & $0.0149_{0.0116}$ &   $0.2060_{0.3197}$\\
Riccati & $0.00001_{1.5 \times 10^{-13}}$    & $0.0671_{1.5 \times 10^{-5}}$ &   $0.00001_{2.1 \times 10^{-13}}$\\
Tilted 2D double well & $9.98_{9.24}$   & $61.56_{18.75}$  &   $15.26_{27.74}$\\
 \hline
\end{tabular}
\end{table}

\pagebreak
\section{Conclusion}
\label{sec:conclusion}

In this paper, we considered infinite-dimensional dynamical systems such as partial differential equations (PDEs) and defined the Koopman superoperator for such systems. The Koopman superoperator acts on operators that take the solution of the underlying system at some initial time as input and maps it to the operator evaluated at the solution after some lag time. We proposed an algorithm called functional EDMD that estimates a projection of the Koopman superoperator onto a finite-dimensional space spanned by a set of basis operators using functional data pairs. This allowed us to compute spectral properties such as eigenvalues and eigenoperators of the Koopman superoperator, to perform system identification, and to predict the evolution of the system. We have shown both theoretically and numerically that the data-driven projected Koopman superoperator is an appropriate tool for obtaining important information about the global behavior of infinite-dimensional systems and for forecasting the dynamics.

There are several limitations and open problems. The main limitation is the lack of a systematic way to choose an operator dictionary. Choosing an appropriate set of basis operators is crucial for system identification as the library needs to be able to represent the right-hand side of the system. There is no obvious way to choose basis operators, unless we have additional information about the system. This however, is an open problem pertaining not only to our proposed algorithm, but to many EDMD and PDE-FIND variants. Another weakness of our algorithm is its susceptibility to noisy input data. We have observed that contaminated input data has a negative impact on the accuracy of the approximation of the projected Koopman superoperator.

The problem of finding an appropriate dictionary is a limitation that is present in many system identification algorithms and hence many dictionary learning or dictionary-free methods have been proposed \cite{MPWN18, li2017extended, tabish_2025, dictionary_free}. The former motivates the addition of a deep learning pre-processing step to our functional EDMD algorithm that learns an appropriate operator dictionary, prior to the estimation of the Koopman superoperator. Another modification of our proposed algorithm could be using techniques inspired by robust statistics \cite{spde} to make our algorithm more resilient to contaminated functional input data, and hence more applicable to real-world problems. An interesting future direction would be to define and estimate the Koopman superoperator for random infinite-dimensional dynamical systems, such as stochastic partial differential equations \cite{spde}. Furthermore, one could investigate the estimation  and interpretation of eigenoperators further, in order to potentially obtain information about metastability or other dominant characteristic patterns and their timescales. We will return to these problems in future work.

\begin{appendices}

\section{Constructing a distribution over $\Hh$}
\label{app:distrHh}

The construction of a distribution over the Hilbert space $\Hh$ was inspired by \cite[Section 4]{distributional_koopman} and adapted to fit our framework. The notation is outlined in Table~\ref{tab:notation_hilbert}. The goal of this subsection is twofold: first, to define the integration over the space $\Hh$, and to then derive an inner product for~$\mathbb{W}$. These notions are used throughout the paper, but they are especially important for the convergence proof, see Theorem~\ref{thm:convergence}.

We want to study the convergence properties of the estimated Koopman superoperator. For this, we need to be able to integrate over the space $\Hh$. In order to define a distribution over functions, we will use the random measure
\begin{equation*}
    \Lambda \colon (\mathbb{S}, \mathcal{F}_1, \mathbf{S}) \rightarrow \Hh,
\end{equation*}
where $\mathbb{S}$ is a parameter space, and $(\mathbb{S}, \mathcal{F}_1, \mathbf{S})$ is a probability space. The space $\Hh$ is endowed with the $\sigma$-algebra $\mathcal{F}_2$ associated with the weak-* topology. Intuitively, we map each parameter to a function or, in other words, we parametrize the family of functions $\Hh$. We assume that the range of $\Lambda$ is dense in $\Hh$ and the support of the probability distribution $\mathbf{S}$ is the whole space $\mathbb{S}$.

In order to build a measure over $\Hh$, we make use of the pushforward measure $\mathbf{Q} = \Lambda \# \mathbf{S}$, acting on $\Hh$ (see \cite[Section 2]{distributional_koopman} for more details).

\begin{definition}[Pushforward measure]
\label{def:pushforward} Let $(X,B_X)$ and $(Y,B_Y)$ be measurable spaces with $B_X$ and $B_Y$ being $\sigma$-algebras on $X$ and $Y$, respectively. Let $f \colon X \rightarrow Y$ be a measurable function and $\mu$ a measure on $X$. The pushforward measure $f \# \mu$ of $\mu$ under $f$ is a measure on $Y$ defined by
\begin{equation*}
    f \# \mu(B) = \mu(f^{-1}(B)),
\end{equation*}
for all $B \in B_Y$.
\end{definition}

Since $\Lambda$ is dense in $\Hh$, this ensures that we have a well-defined inner product over $\Hh$. Suppose $\{u_j\}_{j=1}^m \subset \Hh$ are drawn from $\mathbf{Q}$. Let $\mathcal{W} \in \mathbb{W}$, then we have
\begin{equation*}
\begin{aligned}
    \frac{1}{m} \sum_j  \mathcal{W}(u_j) &= \int \mathcal{W}(u) \,\mathrm{d}\mathbf{Q}_m(u), \quad \text{with }  \mathbf{Q}_m = \frac{1}{m} \sum_j \delta_{u_j},
    \end{aligned}
\end{equation*}
where
\begin{equation*}
    \int \mathcal{W}(u) \delta_{u_j}(u) \,\mathrm{d}u = \mathcal{W}(u_j).
\end{equation*}
Suppose $s_j \in \Lambda^{-1}(u_j)$,
and $\mathbf{S}_m = \frac{1}{m} \sum_j \delta_{s_j}$, then we also have
\begin{equation*}
\begin{aligned}
    \frac{1}{m} \sum_j \mathcal{W}(u_j) &= \frac{1}{m} \sum_j\mathcal{W}(\Lambda (s_j)) =\int_{\mathbb{S}} \mathcal{W}(\Lambda (s)) \,\mathrm{d}\mathbf{S}_m(s).
\end{aligned}
\end{equation*}
By the strong law of large numbers (and the fact that $\mathcal{W} \circ \Lambda$ is bounded), we have $\mathbf{S}_m \xrightarrow[m \rightarrow \infty]{a.s.} \mathbf{S}$ and hence
\begin{equation*}
\begin{aligned}
    \lim_{m \rightarrow \infty}\frac{1}{m} \sum_j \mathcal{W}(u_j) &=  \lim_{m \rightarrow \infty} \int \mathcal{W}(u)  \,\mathrm{d}\mathbf{Q}_m (u) = \int \mathcal{W}(u) \, \mathrm{d}\mathbf{Q}(u).
    \end{aligned}
\end{equation*}

\begin{theorem}
Let $\Lambda \colon \mathbb{S} \rightarrow \Hh$ be a dense random measure. Then
\begin{equation*}
\begin{aligned}
    \langle \mathcal{W}_1, \mathcal{W}_2 \rangle_{\mathbf{Q}} &= \lim_{m \rightarrow \infty} \int_M \langle \mathcal{W}_1(u), \mathcal{W}_2(u) \rangle_{\Hh}  \, \mathrm{d}\mathbf{Q}_m (u) =  \int_M \langle \mathcal{W}_1(u), \mathcal{W}_2(u) \rangle_{\Hh} \, \mathrm{d}\mathbf{Q}(u)
    \end{aligned}
\end{equation*}
defines an inner product on $\mathbb{W}$.
\end{theorem}
 
\begin{proof}
Let $\mathcal{W}_1, \mathcal{W}_2, \mathcal{W}_3 \in \mathbb{W}$. Symmetry holds because
\begin{equation*}
\begin{aligned}
    \langle \mathcal{W}_1, \mathcal{W}_2 \rangle_{\mathbf{Q}} &=\int \langle \mathcal{W}_1(u), \mathcal{W}_2(u) \rangle_{\Hh} \,\mathrm{d}\mathbf{Q}(u) = \int \langle \mathcal{W}_2(u), \mathcal{W}_1(u) \rangle_{\Hh} \,\mathrm{d} \mathbf{Q}(u) = \langle \mathcal{W}_2, \mathcal{W}_1 \rangle_{\mathbf{Q}}.
    \end{aligned}
\end{equation*}
We also have linearity in the first argument since, for $\alpha \in \mathbb{C}$,
\begin{align*}
     \langle \alpha \mathcal{W}_1+\mathcal{W}_2, \mathcal{W}_3 \rangle_{\mathbf{Q}}
     &=\int \langle \alpha  \mathcal{W}_1(u)+\mathcal{W}_2(u), \mathcal{W}_3(u) \rangle_{\Hh} \,\mathrm{d} \mathbf{Q}(u) \!\\&= \!\int \!\alpha \langle \mathcal{W}_1(u),\mathcal{W}_3(u) \rangle_{\Hh} \!+\! \langle \mathcal{W}_2(u),\mathcal{W}_3(u) \rangle_{\Hh} \,\mathrm{d}\mathbf{Q}(u) \\
     &= \alpha \langle \mathcal{W}_1, \mathcal{W}_3 \rangle_{\mathbf{Q}}+\langle \mathcal{W}_2, \mathcal{W}_3 \rangle_{\mathbf{Q}}.
\end{align*}
Positive semi-definiteness holds due to the fact that $\|\mathcal{W}_1(u)\|_{\Hh}^2 \geq 0$, and hence
\begin{align*}
    \int \| \mathcal{W}_1(u)\|_{\Hh}^2 \,\mathrm{d}\mathbf{Q}(u) \geq 0.
\end{align*}
Lastly, to prove positive definiteness (i.e., that $\langle \mathcal{W}_1, \mathcal{W}_1\rangle_{\mathbf{Q}} = 0$ implies $\mathcal{W}_1=0$), we assume that
$ \int \|\mathcal{W}_1(u)\|_{\Hh}^2 \,\mathrm{d}\mathbf{Q}(u) = 0$. Since $\| \mathcal{W}_1(u)\|_{\Hh}^2 \geq 0$, $ \int \| \mathcal{W}_1(u)\|_{\Hh}^2 \,\mathrm{d}\mathbf{Q}(u) = 0$ implies that $\| \mathcal{W}_1(u)\|_{\Hh}=0$ a.e. and hence that $\mathcal{W}_1(u)=0$ (by the fact that $\langle \cdot , \cdot \rangle_{\Hh}$ is an inner product) for $\mathbf{Q}$-almost every $u$. The support of $\mathbf{Q}$ is the closure of $\Lambda(\mathbb{S})$.

We will prove by contradiction that $\mathcal{W}_1(u)=0$ for all $u \in \Hh$. Suppose that there exists $u_0 \in \Lambda(\mathbb{S})$ such that $\mathcal{W}_1(u_0) \neq 0$. By continuity of $\mathcal{W}_1$, there exists an open set $U$ in the closure of $\Lambda(\mathbb{S})$ such that $\mathcal{W}_1(u) \neq 0$ for $u \in U$. This contradicts the fact that $\mathcal{W}_1(u)=0$ for $\mathbf{Q}$-almost every $u$ because the support of $\mathbf{Q}$ is dense in $\Hh$. Since $\Lambda(\mathbb{S})$ is dense in $\Hh$, we conclude that $\mathcal{W}_1(u)=0$ for all $u \in \Hh$. Hence, $\langle \cdot, \cdot \rangle_{\mathbf{Q}}$ defines an inner product on $\mathbb{W}$.
\end{proof}
\begin{table}
    \centering
    \caption{Notation table for constructing distribution over $\Hh$}
    \label{tab:notation_hilbert}
\begin{tabular}{
|p{1.5cm}||p{3cm}|p{4.2cm}|p{4.8cm}|  }
 \hline
 \multicolumn{4}{|c|}{Notation} \\
 \hline
 Name & Class & Definition & Explanation\\
 \hline
 $\Hh$   & Set of functions & $( \Hh, \mathcal{F}_2)$ & $u \in \Hh$, $u:M \rightarrow \mathbb{R}$\\
   $\mathcal{F}_1$ & Sigma algebra & $(\mathbb{S}, \mathcal{F}_1)$ &  Sets of $\mathbb{S}$\\
   $\mathcal{F}_2$ & Sigma algebra &$(\Hh, \mathcal{F}_2)$  &  Sets of $\Hh$\\
 $\mathbf{S}$ & Measure    & $\mathbf{S} \colon \mathcal{F}_1 \rightarrow [0, +\infty]$  &  \\
  $\mathbf{S}_m$ & Measure  & $\mathbf{S}_m \colon \mathcal{F}_1 \rightarrow [0, +\infty]$ &  $\mathbf{S}_m = \frac{1}{m} \sum_j \delta_{s_j}$ \\
   $\mathbf{Q}$ & Measure   &  $\mathbf{Q} \colon \mathcal{F}_2 \rightarrow [0, +\infty]$ & $\mathbf{Q}(U) = \mathbf{S}(\Lambda^{-1}(U))$, $U \in \mathcal{F}_2$ \\
 $\mathbf{Q}_m$ & Measure & $\mathbf{Q}_m \colon \mathcal{F}_2 \rightarrow [0, +\infty]$ &  $\mathbf{Q}_m = \frac{1}{m} \sum_j \delta_{u_j}$ \\
    $\Lambda$ & Random measure & $\Lambda \colon (\mathbb{S}, \mathcal{F}_1, \mathbf{S}) \rightarrow (\Hh,\mathcal{F}_2)$ & \\
 \hline
\end{tabular}
\end{table}

\begin{example}
    The mean-field Ornstein--Uhlenbeck process is governed by the following McKean--Vlasov PDE
    \begin{align*}
    \frac{\partial u}{\partial t} &= \frac{1}{\beta} \frac{\partial^2 u}{\partial x^2} + \kappa \frac{\partial u}{\partial x} \int (x - y) \ts u(y,t) \,\mathrm{d}y + \kappa u, \\
    u(x,0)    &= u_0(x), \quad x \in \mathbb{X},
\end{align*}
with the corresponding McKean--Vlasov SDE being
\begin{align*}
    \mathrm{d} X_t = \kappa (X_t - \mathbb{E}[X_t]) \ts \mathrm{d}t +  \sqrt{\tfrac{2}{\beta}} \ts \mathrm{d} W_t, \quad X_0 \sim u_0,
\end{align*}
with $\kappa \in \mathbb{R}$ and $\beta>0$. Let $x \in \mathbb{X} = \mathbb{R}$ ($X_t \in \mathbb{X}$), and let $a,b \in \mathbb{R}$ with $a<b$.
If $u_0$ is a Gaussian function, then the solution $u_t$ is also a Gaussian function for all $t$ (see \cite[Chapter 5]{sde_book}). Choose the domain of operators to be
\begin{equation*}
    \mathbb{D} = \left\{ \frac{e^{-(x-\mu)^2/(2 \sigma^2)}}{\sqrt{2 \pi \sigma^2}}; \mu \in [a,b], \sigma \in [\sigma_0, \sigma_\infty]  \right\},
\end{equation*}
where $\sigma_{\infty}^2 = \frac{1}{\beta \kappa}$ (corresponding to the equilibrium distribution) and $\sigma_0$ is chosen arbitrarily with $\sigma_0 \in (0,\sigma_\infty)$.
Let the choice of operators that span $\mathbb{W}_n$ with $n=6$ be
\begin{align*}
    W_1(u)&=u,  & W_2(u) &= \frac{\partial u}{\partial x}, 
    \\ W_3(u) &= x \frac{\partial
    u}{\partial x}, &
     W_4(u) &= \frac{\partial u}{\partial x} \int y u(y, \cdot) \,\mathrm{d}y, 
     \\ W_5(u) &= \frac{\partial^2 u}{\partial x^2}, & W_6(u) &= x \frac{\partial^2 u}{\partial x^2}.
\end{align*}
Let $\rho =\frac{e^{-(x-\mu)^2/(2 \sigma^2)}}{\sqrt{2 \pi \sigma^2}} $, then the space $\mathbb{H}$ is the span of the following functions
\begin{equation*}
\begin{aligned}
        \Hh =& \mspan  \big\{ \rho, \frac{x-\mu}{\sigma^2} \rho, \frac{x(x-\mu)}{\sigma^2}\rho, \frac{-1}{\sigma^2}\rho + \frac{(x-\mu)^2}{\sigma^4}\rho,  x \qty(\frac{-1}{\sigma^2}\rho + \frac{(x-\mu)^2}{\sigma^4}\rho); \mu \in [a,b], \sigma \in [\sigma_0, \sigma_\infty]  \big\}.
        \end{aligned}
\end{equation*}
Generating i.i.d. samples from $\mathbb{D}$ involves taking uniformly random samples from $[a,b] \times [\sigma_0, \sigma_\infty]$.
\end{example}

\section{Simulation settings}
\label{app:comparison_section}
 
\centering
\begin{tabular}{ |P{4.5cm}|P{3.8cm}|P{2.2cm}|P{4cm}|   }
 \hline
 \multicolumn{4}{|c|}{Korteweg–De Vries (KdV) equation} \\
 \hline
\rowcolor{lightgray} Equation & Initial condition & Boundary conditions &Basis operators\\
 \hline
$\frac{\partial u}{\partial t} = -6u \frac{\partial u}{\partial x} - \frac{\partial^3 u}{\partial x^3}$   &  $0.5 \frac{c}{\cosh(0.5\sqrt{c}x+d)^2}$ &   &
$\mathcal{W}_1 = u$, $\mathcal{W}_2 = u \frac{\partial u}{\partial x}$, \\
& $c \sim \operatorname{Unif}[1,1.5]$  & &
$\mathcal{W}_3 = \frac{\partial ^2 u}{\partial x^2}$, $\mathcal{W}_4 =\frac{\partial^3 u}{\partial x^3}$,
\\& $d \sim \operatorname{Unif}[0,3]$ & &
$\mathcal{W}_5 = 1$, $\mathcal{W}_6 = u\frac{\partial^2 u}{\partial x^2}$, \\& & &
$\mathcal{W}_7 = x \frac{\partial u}{\partial x}$
\\
 \hline
\rowcolor{lightgray}$\mathbb{X}$ & Grid points & Data pairs & Lag time $\tau$\\
 \hline
$\mathbb{R}$ & $250$ & $98$ &  $0.2$\\
 \hline
\end{tabular}

\vspace{1ex}

\centering

\begin{tabular}{ |P{4.5cm}|P{3.8cm}|P{2.2cm}|P{4cm}|   }
 \hline
 \multicolumn{4}{|c|}{Ornstein--Uhlenbeck PDE} \\
 \hline
\rowcolor{lightgray} Equation & Initial condition & Boundary conditions &Basis operators\\
 \hline
$\frac{\partial u}{\partial t} = \frac{1}{\beta} \frac{\partial^2 u}{\partial x^2} + \kappa x \frac{\partial u}{\partial x}$  &  $\frac{1}{Z}(x+7)^p (7-x)^q $ & Dirichlet &
$\mathcal{W}_1 = u$, $\mathcal{W}_2 = \frac{\partial u}{\partial x}$, \\
\qquad $+ \kappa u  $& $p \sim \operatorname{Unif}\{5,14\}$ & &
$\mathcal{W}_3 = x \frac{\partial u}{\partial x}$, $\mathcal{W}_4 =\frac{\partial ^2 u}{\partial x^2}$,
\\ $\kappa=2, \beta=0.5$ & $q \sim \operatorname{Unif}\{5,14\}$ & &
$\mathcal{W}_5 = 1$, $\mathcal{W}_6 = x \frac{\partial^2 u}{\partial x^2}$, \\& & &
$\mathcal{W}_7 = x u$
\\
 \hline
\rowcolor{lightgray}$\mathbb{X}$ & Grid points & Data pairs & Lag time $\tau$\\
 \hline
$[-7, 7]$ & $300$   & $98$ &  $0.01$\\
 \hline
\end{tabular}

\vspace{1ex}

\centering
\begin{tabular}{ |P{4.5cm}|P{3.8cm}|P{2.2cm}|P{4cm}|   }
 \hline
 \multicolumn{4}{|c|}{Burgers' equation} \\
 \hline
\rowcolor{lightgray} Equation & Initial condition & Boundary conditions &Basis operators\\
 \hline
$\frac{\partial u}{\partial t} = - u \frac{\partial u}{\partial x} + \frac{\partial^2 u}{\partial x^2}$ &  $(x^2-1) \cos(a \pi x + b \pi)$ & $u(-1,t)=0 $ &
$\mathcal{W}_1 = u$, $\mathcal{W}_2 = \frac{\partial u}{\partial x}$, \\
 & $a \sim \operatorname{Unif}[0.1,1]$ & $u(1,t)=0$ &
$\mathcal{W}_3 = u \frac{\partial u}{\partial x}$, $\mathcal{W}_4 =\frac{\partial ^2 u}{\partial x^2}$,
\\& $b \sim \operatorname{Unif}[0.5,1]$& &
$\mathcal{W}_5 = 1$, $\mathcal{W}_6 = u \frac{\partial^2 u}{\partial x^2}$
\\
 \hline
\rowcolor{lightgray}$\mathbb{X}$ & Grid points & Data pairs & Lag time $\tau$\\
 \hline
$[-1 , 1]$   & $200$   & $98$ &  $0.01$\\
 \hline
\end{tabular}

\vspace{1ex}

\centering
\begin{tabular}{ |P{4.5cm}|P{3.8cm}|P{2.2cm}|P{4cm}|   }
 \hline
 \multicolumn{4}{|c|}{Heat equation} \\
 \hline
\rowcolor{lightgray} Equation & Initial condition & Boundary conditions &Basis operators\\
 \hline
$\frac{\partial u}{\partial t} = D \frac{\partial^2 u}{\partial x^2} $ &  $\sum_{i=1}^3 a_i \sin(\frac{b_i \pi x}{5})$ & Dirichlet &
$\mathcal{W}_1 = u$, $\mathcal{W}_2 = \frac{\partial u}{\partial x}$, \\ $D=2$
 & $a_i \sim \operatorname{Unif}[0.1,1.5]$ & &
$\mathcal{W}_3 = \frac{\partial ^2 u}{\partial x^2}$, $\mathcal{W}_4 =1$,
\\& $b_i \sim \operatorname{Unif}\{1,5\}$ & &
$\mathcal{W}_5 = x \frac{\partial^2 u}{\partial x^2}$, $\mathcal{W}_6 = u^2$
\\& & &
$\mathcal{W}_7 =x\frac{\partial u}{\partial x}$
\\
 \hline
\rowcolor{lightgray}$\mathbb{X}$ & Grid points & Data pairs & Lag time $\tau$\\
 \hline
$[0 , 10]$   & $300$   & $48$ &  $0.05$\\
 \hline
\end{tabular}

\vspace{1ex}

\centering
\begin{tabular}{ |P{4.5cm}|P{3.8cm}|P{2.2cm}|P{4cm}|   }
 \hline
 \multicolumn{4}{|c|}{Riccati equation} \\
 \hline
\rowcolor{lightgray} Equation & Initial condition & Boundary conditions & Basis operators\\
 \hline
$\frac{du}{dt} = au +  bu^2 $ & $\frac{1}{5}\cos(cx+d)$ & &
$\mathcal{W}_1 = u$, $\mathcal{W}_2 = 1$, \\
$a=2, b=1$ & $c \sim \operatorname{Unif}[1,3]$ & &
$\mathcal{W}_3 = u^2$, $\mathcal{W}_4 =u^3$,\\
 & $d \sim \operatorname{Unif}[0,3]$ & &
$\mathcal{W}_5 = u^4$, $\mathcal{W}_6 = u^5$ \\ 
& & & $\mathcal{W}_7 =u^6$ \\
 \hline
\rowcolor{lightgray}$\mathbb{X}$ & Grid points & Data pairs & Lag time $\tau$\\
 \hline
$[0 , 2 \pi]$   & $200$   & $98$ &  $0.01$ \\
 \hline
\end{tabular}

\vspace{1ex}

\centering
\begin{tabular}{ |P{4.5cm}|P{3.8cm}|P{2.2cm}|P{4cm}|   }
 \hline
 \multicolumn{4}{|c|}{Two-dimensional tilted double well PDE} \\
 \hline
\rowcolor{lightgray} Equation & Initial condition & Boundary conditions &Basis operators\\
 \hline
$\frac{\partial u}{\partial t} = - \frac{\partial ((4x - 4x^3) u)}{\partial x} + \frac{\partial (2yu)}{\partial y}$  &  $\frac{1}{2 \pi \sigma^2} e^{-\frac{\qty((x-x_0)^2+(y-y_0)^2)}{(2 \sigma^2)}}$ & Neumann &
$\mathcal{W}_1 = u$, $\mathcal{W}_2 = x \frac{\partial u}{\partial x}$, \\
\qquad $+\frac{\partial^2 (0.7 u)}{\partial x^2} +\frac{\partial^2 (0.5 u)}{\partial y^2}  $& $x_0 \sim \operatorname{Unif}[-0.5,0.5]$ & &
$\mathcal{W}_3 = x^3 \frac{\partial u}{\partial x}$, $\mathcal{W}_4 =x^2 u$,
\\ \qquad $+\frac{\partial^2 (0.5 xu)}{\partial x \partial y}$ & $y_0 \sim \operatorname{Unif}[-0.5,0]$ & &
$\mathcal{W}_5 = y\frac{\partial u}{\partial y}$, $\mathcal{W}_6 = \frac{\partial u}{\partial y}$, \\& $\sigma \sim \operatorname{Unif}[0.1,0.4]$ & &
$\mathcal{W}_7 = \frac{\partial ^2 u}{\partial x^2}$, $\mathcal{W}_8 = \frac{\partial ^2 u}{\partial y^2}$,
\\ & & & $\mathcal{W}_9 = x\frac{\partial ^2 u}{\partial x \partial y}$ \\
 \hline
\rowcolor{lightgray}$\mathbb{X}$ & Grid points & Data pairs & Lag time $\tau$\\
 \hline
$[-2,2] \times [-1.5,1.5]$   & $150 \times 120$   & $40$ &  $0.1$\\
 \hline
\end{tabular}
 
\end{appendices}

\bibliographystyle{unsrturl}
\bibliography{biblio}

\section*{Declarations}

\subsection*{Acknowledgments}
We would like to thank Christof Sch\"utte, Stefanie Winkelmann and Nata\v{s}a Djurdjevac Conrad for many interesting discussions about the significance of the Koopman superoperator and the possible interpretations of the eigenoperators.

\subsection*{Funding}
E.I. was supported by the EPSRC Centre for Doctoral Training in Mathematical Modelling, Analysis and Computation (MAC-MIGS) funded by the UK Engineering and Physical Sciences Research Council (grant EP/S023291/1), Heriot--Watt University and the University of Edinburgh. 

\subsection*{Conflict of interest}
The authors declare no competing interests.

\subsection*{Data availability}
Code will be available on github at https://github.com/irini3ioannou-ed/Data-driven-approximation-of-the-Koopman-superoperator-for-infinite-dimensional-systems.

\subsection*{Author contribution}
E.I. : Conceptualization, Methodology, Software, Formal analysis, Writing - Original Draft, Writing - Review and Editing, Visualization.
\\T.S. : Conceptualization, Methodology, Writing - Review and Editing, Supervision.
\\S.K. : Conceptualization, Methodology, Writing - Review and Editing, Supervision.

\subsection*{AI disclaimer}
The authors did not use any AI or AI-assisted technologies in the writing of this manuscript. AI was used for coding the numerical solutions of the Burgers' equation and the KdV equation. 

\end{document}